\documentclass[11pt,reqno]{amsart}
\usepackage[a4paper,margin=27mm,headheight=14pt]{geometry}
\usepackage{amsmath,amsthm,mathtools,booktabs,longtable,array}
\usepackage[lining,tabular,scale=.9]{FiraSans}
\usepackage[tt=false,semibold]{libertine}
\usepackage[libertine,timesmathacc,smallerops]{newtxmath}
\usepackage[lining,scaled=.8]{FiraMono}
\usepackage[cal=boondox,frak=euler]{mathalpha}
\usepackage{xcolor}
\usepackage{microtype}
\usepackage{enumitem,needspace}
\usepackage[hidelinks]{hyperref}
\usepackage{comment}
\hypersetup{pdftitle={Essential p-dimension of split simple algebraic groups},pdfauthor={Sixuan Gu, Danny Ofek, Jiu-Kang Yu},pdfsubject={Preprint}}
\numberwithin{equation}{section}
\newtheorem{theorem}{Theorem}[section]
\newtheorem{proposition}[theorem]{Proposition}
\newtheorem{lemma}[theorem]{Lemma}
\newtheorem{corollary}[theorem]{Corollary}
\theoremstyle{definition}
\newtheorem{definition}[theorem]{Definition}
\theoremstyle{remark}
\newtheorem{remark}[theorem]{Remark}

\DeclareMathOperator{\ed}{ed}

\DeclareMathOperator{\trdeg}{trdeg}
\DeclareMathOperator{\SL}{SL}
\DeclareMathOperator{\GL}{GL}
\DeclareMathOperator{\PGL}{PGL}
\DeclareMathOperator{\SO}{SO}
\DeclareMathOperator{\OO}{O}
\DeclareMathOperator{\Sp}{Sp}

\DeclareMathOperator{\PGSp}{PGSp}
\DeclareMathOperator{\Spin}{Spin}
\DeclareMathOperator{\HSpin}{HSpin}
\DeclareMathOperator{\Lie}{Lie}
\DeclareMathOperator{\Hom}{Hom}
\DeclareMathOperator{\End}{End}

\DeclareMathOperator{\Stab}{Stab}

\DeclareMathOperator{\ind}{ind}
\DeclareMathOperator{\diag}{diag}
\DeclareMathOperator{\tr}{tr}

\DeclareMathOperator{\Gr}{Gr}

\newcommand{\F}{\mathbb F}
\newcommand{\Z}{\mathbb Z}
\newcommand{\Q}{\mathbb Q}

\newcommand{\PP}{\mathbb P}
\newcommand{\Gm}{\mathbb G_m}
\newcommand{\kbar}{\overline{k}}
\newcommand{\ad}{\mathrm{ad}}
\renewcommand{\sc}{\mathrm{sc}}
\newcommand{\eps}{\varepsilon}

\newcommand{\Ctet}{\mathcal C}

\newcommand{\sll}{\mathfrak{sl}}

\newcolumntype{L}[1]{>{\raggedright\arraybackslash}p{#1}}
\setlist{itemsep=2pt,topsep=4pt}

\theoremstyle{plain}
\newtheorem{conjecture}[theorem]{Conjecture}

\theoremstyle{remark}
\newcommand{\cB}{\mathcal{B}}

\newcommand{\im}{\operatorname{im}}

\newcommand{\Gal}{\operatorname{Gal}}

\newcommand{\Aut}{\operatorname{Aut}}

\newcommand{\PGO}{\operatorname{PGO}}

\newcommand{\PSO}{\operatorname{PGO}^+} 

\newcommand{\Spec}{\operatorname{Spec}}

\newcommand{\Char}{\operatorname{char}}

\newcommand{\Frac}{\operatorname{Frac}}
\newcommand{\bC}{\mathbb{C}}

\newcommand{\bZ}{\mathbb{Z}}

\theoremstyle{remark}

\title[Essential $p$-dimension of split simple groups]{Essential $p$-dimension of split simple algebraic groups}
\author{Sixuan Gu}

\author{Danny Ofek}   
\address{Department of Mathematics\\
	University of British Columbia\\
	Vancouver, BC V6T 1Z2\\Canada}
\email{dannyofe@math.ubc.ca}
\thanks{Danny Ofek was supported by a postgraduate scholarship from the Natural Sciences and Engineering Research Council of Canada, reference number 601234.}

\author{Jiu-Kang Yu}

\date{\today}
\begin{document}
\begin{abstract}
We complete the computation of the essential $p$-dimension of split absolutely almost-simple linear algebraic groups over a field of characteristic different from $p$.
\end{abstract}
\maketitle
\tableofcontents

\section{Introduction}\label{sec:introduction}

Let $G$ be a linear algebraic group over a field $k$ and let $p$ be a prime different from $\Char(k)$. Informally speaking, the \emph{essential $p$-dimension} of $G$, denoted $\ed_k(G;p)$, is 
the number of algebraically independent parameters needed to define an arbitrary $G$-torsor up to extensions of degree prime to $p$; see Section~\ref{sec:fields-torsors} for a formal definition. 
Since it was first defined in \cite{reichstein-youssin}, numerous authors have contributed to the project of computing the essential $p$-dimension of all split almost simple groups; for a  recounting of the historical development and the applications of this project, see the survey papers \cite{merkurjev-survey},\cite{reichstein-icm-essential}. 

\subsection{Main results}
For the rest of this section we assume $G$ is split and absolutely almost-simple. Let $p\neq \operatorname{char}k$ be a prime. The following tables, together with the previously known cases recalled below, complete the computation of $\operatorname{ed}_k(G;p)$.
\begin{theorem}\label{thm:main}
\textup{(a)} Assume $\Char(k)\ne2$. Let $n=qm$, where $q$ is a power of two and $m\ge3$ is odd. 
\begin{center}
\normalfont
\begin{tabular}{@{}llcl@{}}
\toprule
$G$ & Range & $\ed_k(G)=\ed_k(G;2)$ & Proposition\\
\midrule
$\PGO_n^+$ & $q\geq 2$ & $((m-2)q^2+n)/2$ & \ref{prop:odd-classical}\\
$\PGSp_n$ & $q\ge4$, $n\ne12$ & $((m-2)q^2-n)/2$ & \ref{prop:odd-classical}\\
$\PGSp_{12}$ & $q=4$, $m=3$ & $7$ & \ref{prop:pgsp12}\\
\bottomrule
\end{tabular}
\end{center}

\noindent\textup{(b)} Assume $p\neq \operatorname{char}(k)$ is a prime.
\begin{center}
\normalfont
\begin{tabular}{@{}lccl@{}}
\toprule
$G$ & $p$ & $\ed_k(G;p)$ & Proposition\\
\midrule
$\HSpin_{12}$ & 2 & 6 & \ref{prop:halfspin12}\\
$E_7^{\sc}$ & 2 & 11 & \ref{prop:e7two}\\
$E_7^{\ad}$ & 2 & 27 & \ref{prop:e7two}\\
$\HSpin_{16}$, $E_8$ & 2 & 72 & \ref{prop:e8two}\\
$E_8$ & 3 & 22 & \ref{prop:e8three}\\
$E_6^{\ad}$ & 3 & 12 & \ref{prop:e6ad}\\
\bottomrule
\end{tabular}
\end{center}
\noindent Moreover, $\ed_k(E_7^{\sc})=11$ if $\Char(k)\ne2,3$.
\end{theorem}

We now give the complete list of values of $\ed_k(G;p)$ by type.

\subsection{Type $A$}
For a positive integer $a$, let $v_p(a)$ be the largest integer $e\geq 0$ such that $p^e\mid a$. Let $d$ be a positive divisor of $n>1$. We set $r=v_p(n), \ s=v_p(d)$. The essential $p$-dimension of a split almost simple group of type $A_{n-1}$ is given by the following list:

\begin{equation}\label{eq:A-list}
\ed_k(\SL_n/\mu_d;p)=
\begin{cases}
0,&s=0,\\
2,&s=r=1,\\
5,&(p,r,s)=(2,2,1),\\
p^{2r-2}+1,&s=r\ge2,\\
p^{2r-2}+p^{r-s}+1,&0<s<r,\ (p,s)\ne(2,1),\\
2^{2r-4}+2^{r-1}+1,&p=2,\ s=1,\ r\ge3.
\end{cases}
\end{equation}
The case $r=s=1$ is due to
Reichstein-Youssin \cite[Lemma~8.5(7)]{reichstein-youssin} for $k$ algebraically closed of characteristic zero. Their proof generalizes to arbitrary $k$ with $\Char(k)\neq p$ by \cite[Theorem 1.2]{gille-reichstein}. A proof of the case $r=s=p=2$ was first announced by Rost in \cite{rost2000computation}. Merkurjev proved \eqref{eq:A-list} for $r=s=2$ by different means in \cite{merkurjev-PGLp^2}. See \cite{chernousov2013essential} for a proof of the cases $r=2, s=1$, $r\leq3,s=1, p=2$ and $r=3,s=2,p=2$, which is based on \cite{baek2012essential}.
The upper bounds for $s\geq 1$ are due to Chernousov-Merkurjev \cite{chernousov2013essential}. The bound $\ed_k(\PGL_{p^r};p) \leq p^{2r-2}+1$ for $r\geq 2$ was obtained earlier by Ruozzi \cite{ruozzi}. The remaining matching lower bounds were obtained by Baek in \cite{baek2026essential}.

\subsection{Type $C$}
For groups of types $B$, $C$, and $D$, the torsion index is a power of two. Hence $\ed_k(G;p)=0$ for every odd prime $p\ne\Char(k)$, including when $\Char(k)=2$ \cite[Introduction and Theorem~1.1]{totaro-spin}.
Let $n\ge2$ be even. We have $\ed_k(\Sp_n;p) = 0$ for every $p$ because $\Sp_n$ is special; see \cite[\S3e]{merkurjev-survey}. 
To describe the essential dimension of projective symplectic groups write $n=qm$, where $q=2^{v_2(n)}$ and
$m$ is odd. Then
\begin{equation}\label{eq:c-list}
\ed_k(\PGSp_n;2)=
\begin{cases}
m+1,&q=2,\\
4,&n=4,\\
8,&n=8,\\
7,&n=12,\\
n^2/8-n/2,&m=1,\ n\ge16,\\
(m-2)q^2/2-n/2,&q\ge8,\ m\ge3,\ \text{or }q=4,\ m\ge5.
\end{cases}
\end{equation}
The equality $\ed_k(\PGSp_n)=\ed_k(\PGSp_n;2)$ holds except possibly when $m=1, n\geq 16$, where it remains open. 
The case $q=2$ is due to MacDonald \cite[Proposition~5.1]{macdonald2008cohomological}. The value for $n=4$ follows from $\PGSp_4\simeq\SO_5$. For $n=2^r$ with $r\ge3$, see Baek \cite[Theorem~6.4 and Proposition~6.5]{baek2026essential}. The degree twelve case is Proposition~\ref{prop:pgsp12}. The remaining cases follow from Proposition~\ref{prop:odd-classical}.

\subsection{Types $B$ and $D$} 

Let $n\geq 3$. Write $n=qm$, where $q=2^{v_2(n)}$. The formula 
\begin{equation}\label{eq:so-list}
 \ed_k(\SO_n)=\ed_k(\SO_n;2)=n-1
\end{equation}
is due to Reichstein and Reichstein-Youssin \cite{reichstein2000notion}, \cite{reichstein-youssin} in characteristic zero. %Theorem~10.4 and Example~12.7
In odd characteristic, it follows from \cite[Proposition 6]{chernousov2006lower}.  For $n\ge15$, we have
\begin{equation}\label{eq:spin-list}
 \ed_k(\Spin_n;2)=\ed_k(\Spin_n)=
 \begin{cases}
 2^{(n-1)/2}-n(n-1)/2,&n\text{ odd},\\
 2^{(n-2)/2}-n(n-1)/2,&n\equiv2\pmod4,\\
 2^{(n-2)/2}+q-n(n-1)/2,&n\equiv0\pmod4.
 \end{cases}
\end{equation}
See \cite{brv-annals}, \cite{chernousov2014essential} in characteristic zero and \cite[Corollary~1.3]{garibaldi2017spinors} for the general case. For the smaller spin groups, the values were obtained in \cite[\S23]{garibaldi2009invariants}. These are recalled in Table~\ref{tab:spin-small} below.
\begin{table}[htbp]
\centering
\caption{Split spin groups in small dimension.}
\label{tab:spin-small}
\begin{tabular}{@{}lrrrrrrrrr@{}}
\toprule
$n$ &$3\le n\le6$&$7$&$8$&$9$&$10$&$11$&$12$&$13$&$14$\\
\midrule
$\ed_k(\Spin_n;2)=\ed_k(\Spin_n)$
&$0$&$4$&$5$&$5$&$4$&$5$&$6$&$6$&$7$\\
\bottomrule
\end{tabular}
\end{table}
For $n\ge8$ divisible by $4$, the essential $2$-dimension of the half-spin group is given by
\begin{equation}\label{eq:halfspin-list}
 \ed_k(\HSpin_n;2)=
 \begin{cases}
 7,&n=8,\\
 6,&n=12,\\
 72,&n=16,\\
 2^{(n-2)/2}-n(n-1)/2,&n\ge20.
 \end{cases}
\end{equation}
The first value follows from the exceptional isomorphism
$\HSpin_8\simeq\SO_8$. The values in dimensions twelve and
sixteen are proved in Sections~\ref{sec:halfspin} and
\ref{sec:e8two}, respectively. The formula for $n\geq 20$ is contained in \cite[Corollary~1.3]{garibaldi2017spinors} and also gives $\ed_k(\HSpin_n)$. 
To describe the essential dimension of projective special orthogonal groups, we may assume $n =qm \ge 6$ is even because $\PGO_{4}^+\cong \PGL_2\times \PGL_2$. Then
\begin{equation}\label{eq:d-list}
\ed_k(\PGO^+_n;2)=
\begin{cases}
n^2/8+n/2,&m=1,\ n\ge8,\\
(m-2)q^2/2+n/2,&m\ge3.
\end{cases}
\end{equation}
The case $m=1$ is due to Baek \cite[Theorem~6.4]{baek2026essential}. For $m\ge3$, Proposition~\ref{prop:odd-classical} gives the same value for $\ed_k(\PGO_n^+)$. When $q=2$ and $\Char(k)\ne2,3$, the matching lower bound was obtained in \cite[Theorem~1.5(6)]{ofek2026essential}.

\subsection{Exceptional groups}
Table~\ref{tab:exceptional} gives the values at $p=2,3,5$;
the essential dimension at every other prime is zero. Entries marked with an asterisk are computed in this paper. The known entries are recorded in \cite[\S3h]{merkurjev-survey}. 
\begin{table}[htbp]
\centering
\caption{Essential $p$-dimension of split exceptional groups.}
\label{tab:exceptional}
\begin{tabular}{@{}lcccl@{}}
\toprule
$G$ & $p=2$ & $p=3$ & $p=5$ & Proposition\\
\midrule
$G_2$ & $3$ & $0$ & $0$ & \\
$F_4$ & $5$ & $3$ & $0$ & \\
$E_6^{\sc}$ & $3$ & $4$ & $0$ & \\
$E_6^{\ad}$ & $3$ & $\mathbf{12}^*$ & $0$ & \ref{prop:e6ad}\\
$E_7^{\sc}$ & $\mathbf{11}^*$ & $3$ & $0$ & \ref{prop:e7two}\\
$E_7^{\ad}$ & $\mathbf{27}^*$ & $3$ & $0$ & \ref{prop:e7two}\\
$E_8$ & $\mathbf{72}^*$ & $\mathbf{22}^*$ & $3$ & \ref{prop:e8two}, \ref{prop:e8three}\\
\bottomrule
\end{tabular}
\end{table}

\subsection{AI disclosure} 

We used AI assistants Gemini, ChatGPT and Claude extensively in all aspects of the preparation of this paper. They helped us search the literature, proofread drafts, and construct proofs.
All statements and proofs have been verified by the authors, who are solely responsible for the contents of this paper.

\section{Notation}\label{sec:notation}

\subsection{Groups and lattices}
We fix a basefield $k$ and a prime $p\neq \Char(k)$. An \emph{algebraic group} is a group scheme of finite type over $k$. For a diagonalizable group $T$, we write $X^*(T)=\Hom(T,\Gm)$. For a finite abelian group $M$, let $M^{\mathrm D}$ be its Cartier
dual, so $X^*(M^{\mathrm D})=M$. In particular $(\Z/n\Z)^{\mathrm D}=\mu_n$ over every field. We will often use the fact that a surjection $X^*(T)\twoheadrightarrow M$ dualizes to an inclusion $M^{\mathrm D}\hookrightarrow T$.
We denote by $Q(\Phi)$ and $P(\Phi)$ the
root and weight lattices associated to a root system $\Phi$. For any maximal torus $T\subset G$, we set
$W(G,T)=N_G(T)/T$.

\subsection{Fields, torsors, and essential dimension}\label{sec:fields-torsors}
For every field extension $F/k$, we denote the pointed set of isomorphism classes of fppf $G$-torsors over $F$ by $H^1(F,G)$. 
The essential dimension of a $G$-torsor $\xi$ over an extension $F/k$ is given by
\[
 \ed_k(\xi)=\min\{\trdeg_kF_0:
        k\subset F_0\subset F,\ \xi\text{ descends to }F_0\}.
\]
Its essential $p$-dimension is
\[
 \ed_k(\xi;p)=\min_{[F':F]\text{ prime to }p}
                       \ed_k(\xi_{F'}).
\]
The essential dimension of $G$ is given by the supremum
$$\ed_k(G) = \sup\Big\{ \ed_k(\xi) \mid  \xi\in H^1(F,G) \ \text{ for some field }F/k\Big\}.$$
The essential $p$-dimension $\ed_k(G;p)$ is defined by replacing $\ed_k(\xi)$ with $\ed_k(\xi;p)$ in the formula above. In particular, for every extension
$K/k$, we have
\begin{equation}\label{eq:base}
 \ed_K(G_K;p)\le\ed_k(G;p)\le\ed_k(G).
\end{equation}
A field $F$ is \emph{$p$-closed} if every finite extension of $F$ has
$p$-power degree. When $\operatorname{char}F\ne p$, this is
equivalent to $F$ being perfect with pro-$p$ absolute Galois
group. A $p$-closed field is infinite and contains the $p$-th roots
of unity. A $p$-closure $F^{(p)}$ of $F$ is the perfect closure of
$F_s^P$, where $P$ is a Sylow pro-$p$ subgroup of
$\operatorname{Gal}(F_s/F)$. It is $p$-closed, and every finite
intermediate extension of $F^{(p)}/F$ has degree prime to $p$; see
\cite[\S2]{lotscher2013essential2} for example.

An algebraic group $G$ is called \emph{anisotropic} if it contains no non-trivial split tori. A $G$-torsor $\xi\in H^1(k,G)$ is called anisotropic if the twisted group ${}_{\xi}G$ is anisotropic. 

\subsection{Codes and central quotients}
A code is a vector subspace $B\subset\F_p^r$. The support of
$b=(b_i)$ is $\{i:b_i\ne0\}$, and its weight
is the cardinality of this set. Put
\[
 B^\perp=\{a\in\F_p^r:\textstyle\sum_i a_ib_i=0
                    \text{ for all }b\in B\}.
\]
The code is self-dual if $B=B^\perp$ and, when $p=2$, even if 
every word has even weight.
If $L$ has diagonalizable center and
$X^*(Z(L))/pX^*(Z(L))\simeq\F_p^r$, a code $B$ determines a subgroup
\[
 (\F_p^r/B)^{\mathrm D}\subset Z(L)[p]\subset L.
\]
The notation $L/(\F_p^r/B)^{\mathrm D}$ always refers to this
specified central quotient.

\section{Upper bounds and generically free representations}

\subsection{$p$-surjective homomorphisms}

A homomorphism $f:H\to G$ of algebraic groups will be called \emph{$p$-surjective} if every $G$-torsor admits reduction of structure to $H$ after an extension of degree prime to $p$, or equivalently if it is surjective on
torsors over every $p$-closed field. The existence of such a homomorphism implies $\ed_k(G;p)\leq \ed_k(H;p)$; see \cite[Proposition 2.3]{merkurjev-survey}. 

\begin{lemma}\label{lem:weyl}
Let $H\subset G$ be algebraic groups. Assume either 

\smallskip\noindent
(i) $G/H$ is finite etale of degree prime to $p$, or 

\smallskip\noindent
(ii) $G$ is reductive, $T\subset G$ is a split maximal torus, $H$ contains $T$, and the image of $N_H(T)$ in $W(G,T)$  has prime-to-$p$ index.

\smallskip\noindent
Then $H\to G$ is $p$-surjective. In particular, $\ed_k(G;p) \leq \ed_k(H;p)$.
\end{lemma}
\begin{proof}
For Part (i), see the proof of \cite[Lemma 4.1]{mr}. Assume (ii) holds.
Then the homomorphism $N_H(T)\to N_G(T)$ is $p$-surjective by Part (i). Moreover, $N_G(T)\to G$ is $p$-surjective by \cite[Corollary 5.3]{chernousov2008reduction}. Therefore $N_H(T) \to G$ is $p$-surjective. It follows that $H\to G$ is $p$-surjective because $N_H(T)$ is contained in $H$.
\end{proof}

\begin{lemma}\label{lem:intrinsic}
Let $G$ be a smooth linear algebraic group over an infinite field and
$H\subset G$ a closed subgroup. Suppose a $G$-representation $V$
has a dense open $G$-subvariety $O$ and an equivariant morphism
$f:O\to G/H$. Then $H^1(F,H)\to H^1(F,G)$ is surjective for every $F/k$.
The same assertion holds with $O$ an invariant open of $\PP(V)$.
\end{lemma}
\begin{proof}
The map $f$ makes $G/H$ a very versal $G$-variety in the sense of \cite{duncan2015versality}. Therefore for any $G$-torsor $E\to \Spec(F)$, the twisted variety ${}_E(G/H)$ has an $F$-point. It follows that $E$ admits reduction of structure to $H$; see for example \cite[Proposition I.5.37]{serre1997galois}. The assertion for an invariant open of $\PP(V)$ is \cite[Lemma 3.1]{garibaldi2001rost}.
\end{proof}

\subsection{Generically free representations}
Recall that a linear representation $G\to \GL(V)$ is called \emph{generically free} if there exist a $G$-invariant open subset $U\subset V$ such that the scheme-theoretic stabilizer of any point in $U$ is trivial.

\begin{lemma}
\label{lem:prime-to-p-generic-upper}
Let $G$ be a smooth linear algebraic group over a field $k$ of
characteristic different from $p$, and let $N$ be the
kernel of an $G$-representation $V$. If $N$ is finite of order prime
to $p$ and $G/N$ acts generically freely on $V$, then
\[
 \ed_k(G;p)\le\dim V-\dim G.
\]
\end{lemma}
\begin{proof}
The isogeny $G\to G/N$ has degree prime to $p$, so
$\ed_k(G;p)=\ed_k(G/N;p)$ by
\cite[Proposition~3.1(b)]{lotscher2013essential2}.
The generically free $G/N$-representation $V$ gives
\[
 \ed_k(G/N;p)\le\ed_k(G/N)\le\dim V-\dim(G/N)=\dim V-\dim G.\qedhere
\]
\end{proof}

\subsection{Specialization}

The following lemma follows by combining Proposition 5.1 and Theorem A.1 of \cite{reichstein-scavia-specialization} whenever $k$ contains enough roots of unity. We give a self-contained proof which works without that assumption.

\begin{lemma}\label{lem:two-specialization}
Let $\mathcal G$ be a split connected reductive group scheme over $\Z$ and let $p$ be a prime. For every field $k$ of characteristic different
from $p$, we have
\[
\ed_k(\mathcal G_k;p)\leq\ed_{\Q}(\mathcal G_{\Q};p).
\]
\end{lemma}
\begin{proof}
      By \eqref{eq:base}, it
    suffices to treat $k=\F_\ell$ for a prime $\ell\ne p$.
    Let $\alpha\in H^1(F,\mathcal G)$ be a torsor over a $p$-closed field $F/\F_\ell$ such that $\ed(\alpha) = \ed_{\F_\ell}(\mathcal G_{\F_\ell};p)$. 
    Let $W(F)$ be the ring of $\ell$-typical Witt vectors of the perfect
    field $F$. It is a complete discrete valuation ring of characteristic zero
    with uniformizer $\ell$ and residue field $F$.
    Lift $\alpha$ to a torsor $\widetilde\alpha$ using  over $W(F)$ using  \cite[Exp.~XXIV, Proposition~8.1]{SGA3III} and put
    $K_0=\Frac W(F)$. Choose compatible roots of $\ell$, and take a
    $p$-closure $K$ of
    \[
    K_\infty=\bigcup_{n\geq1}K_0(\ell^{1/n}).
    \]
    The valuation on $K$ is henselian, its value group is $\Q$, and
    its residue field is $F$. 
    
    Since $K$ is $p$-closed, the generic fibre of $\widetilde\alpha$
    descends to $\beta\in H^1(E,\mathcal G)$ for a subfield $\Q\subset E\subset K$
    with $\trdeg_{\Q}E\leq \ed_{\Q}(\mathcal{G}_{\Q};p)$.
    Replace $E$ by its relative algebraic closure in $K$.
    This does not change its transcendence degree. Now $E$ is henselian,
    because its henselization embeds algebraically in $K$, and $E$ is
    $p$-closed, because the restriction map of absolute Galois groups
    from $K$ to $E$ is surjective. Moreover, $E$ contains all the chosen
    roots $\ell^{1/n}$, since these are algebraic over $\Q$.
    Thus $v(E^\times)=\Q$.
    
    Apply Chernousov--Gille--Reichstein \cite[Theorem 1.3]{chernousov2008reduction} over
    the localization $\Z_{(\ell)}$. It gives a finite subgroup scheme
    $S\subset \mathcal{G}_{\Z_{(\ell)}}$ such that $\beta$ reduces to $S_E$.
    Since $E$ has characteristic zero, $S_E$ is finite \'etale.
    Choose a cocycle representing this reduction over a finite Galois
    extension $D/E$. Since $E$ is $p$-closed, $[D:E]$ is a power of $p$. Its ramification index is one because $v(E^\times)=\mathbb Q$. By Ostrowski's theorem \cite[Theorem~17.2.1]{efrat2006valuations}, the defect and the inseparable residue degree both divide $[D:E]$. Both are powers of $\operatorname{char}(k) = \ell$, so both are one. Hence the residue extension is separable of degree $[D:E]$, and $D/E$ is unramified. Finiteness of $S$
    gives
    \[
    S(D)=S(\OO_D)
    \]
    by the valuative criterion for properness. Hence the same cocycle,
    viewed in $\mathcal{G}(\OO_D)$, descends along the finite \'etale cover
    $\OO_D/\OO_E$ to a torsor
    $z\in H^1(\OO_E,\mathcal{G})$ whose generic fibre is $\beta$.
    
    The torsors $z_{\OO_K}$ and $\widetilde\alpha_{\OO_K}$ have
    isomorphic generic fibres, so \cite[Theorem 1.3]{guo2024valuation} implies $z_{\OO_K}  = \widetilde\alpha_{\OO_K}$. Taking residues, $\alpha$
    descends to the residue field $E_0$ of $E$. Finally,
    \[
    \trdeg_{\F_\ell}E_0\leq\trdeg_{\Q}E\leq \ed_{\Q}(\mathcal{G}_{\Q};p).
    \]
    The first inequality follows from \cite[Theorem~3.4.3, p.~80]{engler2005valued}.
    Thus $\ed_{\F_\ell}(\alpha)\leq \ed_{\Q}(\mathcal{G}_{\Q};p)$, as we needed to prove.
\end{proof}

	\section{Central indices and lower bounds}
	\label{sec:central-indices}
	Throughout this section $p$ is a prime such that $\Char(k)\ne p$.
	An elementary $p$-group over $k$ means a finite $k$-group isomorphic to $\mu_p^r$ for some $r$.
	\subsection{The key lower bound}
	%The central-character lower bound suggests a formula for essential $p$-dimension. %Geometric uniqueness of minimal centralizers, together with a twisting argument, makes its right-hand side independent of the chosen minimal centralizer.
	%
	%\subsection{Central-character indices and the conjecture}
	Let $C$ be a smooth linear algebraic $k$-group and let
	$D\simeq\mu_p^r\subset Z(C)$ be an elementary $p$-group.
	For any character $\chi\in X^*(D)=\Hom_k(D,\mu_p)$, define
	\begin{equation}\label{eq:central-character-gcd}
		d_C(\chi)=\gcd\{\dim V:0\ne V\text{ is a $k$-representation of }C,
		\ V|_D\text{ is scalar of character }\chi\}.
	\end{equation}
	%The same notation applies to any group containing $A$ centrally.
	The central-character index theorem identifies $d_C(\chi)$ with
	the index of the Brauer class induced by $\chi$ from a generic
	$C/D$-torsor \cite[Theorem~4.4 and Remark~4.5]{karpenko2008essential}; see also
	\cite[Theorem~6.1]{merkurjev-survey}. In particular, $d_C(\chi)$ is a power of $p$.
	Set
	\begin{equation}\label{eq:R-definition}
		R(C,D)=\min_{\mathcal B\text{ an }\F_p\text{-basis of }X^*(D)}
		\sum_{\chi\in\mathcal B}d_C(\chi).
	\end{equation}
	The lower bound \cite[Theorem~6.2]{merkurjev-survey} gives
	\begin{equation}\label{eq:R-lower}
		\ed_k(C;p)\ge R(C,D)-\dim C.
	\end{equation}
	
	\begin{proposition}
		Let $G$ be a smooth linear algebraic $k$-group. If $D\subset G$ is an elementary $p$-subgroup such that $C=C_G(D)$ admits an anisotropic torsor over some $p$-closed extension, then
		\begin{equation}\label{eq:lower_R(C,A)}
			\ed_k(G;p)\ge\ed_k(C;p) \ge  R(C,D)-\dim C.
		\end{equation}
	\end{proposition}
	\begin{proof}
		The $p$-closed field over which $C$ admits an anisotropic
		torsor is perfect and hence contains the perfect closure $k^{\mathrm{perf}}$ of $k$.
		Since $k\subset k^{\mathrm{perf}}\subset k^{(p)}$, \eqref{eq:base} and
		\cite[Lemma~2.3(b)]{lotscher2013essential2} show that passage to
		$k^{\mathrm{perf}}$ preserves the essential $p$-dimensions of $G$ and $C$.
		Applying \cite[Theorem~1.2(1)]{ofek2026essential} over $k^{\mathrm{perf}}$
		gives $\ed_k(G;p)\ge\ed_k(C;p)$. The second inequality is \eqref{eq:R-lower}.
	\end{proof}
	
	\subsection{Toral subgroups of split groups}
	
	Assume $G$ is a split reductive $k$-group and pick a split maximal torus $T\subset G$.  We set $L=X^*(T)$, $W=W(G,T)$, and $\Phi=\Phi(G,T)$. For a finite diagonalizable subgroup $D\subset T$ of $p$-power order put
	\[
	\Phi_D=\{\alpha\in\Phi:\alpha|_D=1\},\qquad
	W_D=\{w\in W:w|_D=\mathrm{id}_D\}.
	\]
	We say that $D$ is \emph{root-free} if $\Phi_D=\varnothing$. Let $A$ be a finite abelian $p$-group. An \emph{$A$-grading on $T$} is a homomorphism $\varepsilon:L\to A$.
    We call the image $\im \varepsilon^D$  of the dual map $\varepsilon^{\mathrm D}:A^{\mathrm D}\to T$ the
	\emph{effective grading group} of $\varepsilon$. Let $D\subset T$ be the effective grading group of $\varepsilon$. By duality, $X^*(D)\subset A$ is the image of $\varepsilon$. In particular, a surjective grading is
	precisely the restriction map $L\twoheadrightarrow X^*(D)$ of a finite
	diagonalizable subgroup $D\subset T$. The grading-preserving Weyl subgroup is 
	\[
	W_\varepsilon=\{w\in W:\varepsilon(w\lambda)=\varepsilon(\lambda)
	\text{ for every }\lambda\in L\}.
	\]
	The dictionary between the two descriptions is
	\begin{equation}\label{eq:grading-dictionary}
		D= \operatorname{im}\varepsilon^{\mathrm D}, \qquad W_D=W_\varepsilon,\qquad
		\Phi_D=\Phi\cap\ker\varepsilon.
	\end{equation}
	
	A \emph{refinement} of $\varepsilon$ is a grading
	$\widetilde\varepsilon:L\to\widetilde A$ into a finite abelian
	$p$-group, together with a homomorphism $\pi:\widetilde A\to A$ such that
	\begin{equation}\label{eq:grading-refinement}
		\varepsilon=\pi\circ\widetilde\varepsilon.
	\end{equation}
	After passage to effective grading groups, $\pi$ is surjective and
	duality identifies this refinement with an inclusion
	$D\subset D'\subset T$. Conversely, every such inclusion gives a
	refinement by restriction of characters. 
	
	\begin{lemma}
		\label{lem:root-free-enlargement}
		Suppose $D\subset D'\subset T$ are finite diagonalizable subgroups of
		$p$-power order such that $\Phi_{D'}=\varnothing$, and $W_{D'}$ contains a
		$p$-subgroup $P_0$ with zero fixed space on
		$L_{\mathbb Q}=L\otimes_{\mathbb Z}\mathbb Q$.
		Then $C_G(D)$ has an anisotropic torsor over a $p$-closed extension.
		
		Equivalently, suppose a grading $\varepsilon:L\to A$ admits a
		refinement $\widetilde\varepsilon:L\to\widetilde A$ such that
		\begin{equation}\label{eq:grading-anisotropy}
			\ker\widetilde\varepsilon\cap\Phi=\varnothing,\qquad
			(L_{\mathbb Q})^{P_0}=0
			\quad\text{for some $p$-subgroup }P_0\subset W_{\widetilde\varepsilon}.
		\end{equation}
		Then $C_G(\operatorname{im}\varepsilon^{\mathrm D})$ admits anisotropic torsors over a $p$-closed extension.
	\end{lemma}
	\begin{proof}
		%The two formulations agree by \eqref{eq:grading-dictionary} and \eqref{eq:grading-refinement}. 
		Choose a Sylow $p$-subgroup $P\subset W_{D'}$ containing $P_0$; it also has zero fixed space.
		Since $D'$ is root-free, \cite[Lemma 12.6]{ofek2026essential} gives an anisotropic
		$C_G(D')$-torsor over a $p$-closed field. In $H=C_G(D)$ we have $D'\subset H$ and
		$C_H(D')=C_G(D')$. Therefore \cite[Corollary 7.6]{ofek2026essential} applied to $H$ implies it admits anisotropic torsors over some $p$-closed field as well. %For a lattice with a finite group action, vanishing of the integral fixed lattice is equivalent to vanishing of its rational fixed space, which also explains the Sylow formulation.
	\end{proof}
	
	\begin{proposition}
		\label{prop:toral-bound}
		Let $D\subset T$ be an elementary $p$-subgroup. If $C=C_G(D)$ has an anisotropic
		torsor over a $p$-closed extension of $k$, then
		\begin{equation}\label{eq:toral-bound}
			\ed_k(G;p)\ge R(C,D)-\dim T-|\Phi_D|.
		\end{equation}
		Let $\varepsilon:L\to A$ be the restriction map to $A = X^*(D)$.  If $\varepsilon$ admits a refinement satisfying \eqref{eq:grading-anisotropy}, then
		\begin{equation}\label{eq:grading-bound}
			\ed_k(G;p)\ge R(C,D)-\dim T-|\Phi\cap\ker\varepsilon|.
		\end{equation}
	\end{proposition}
	\begin{proof}
		The first inequality follows from \eqref{eq:lower_R(C,A)} because the dimension of $C_G(D)$ is $\dim T+|\Phi_D|$. For the grading formulation, use
		Lemma~\ref{lem:root-free-enlargement} to supply the anisotropy hypothesis, and \eqref{eq:grading-dictionary} to identify the root count. \qedhere
	\end{proof}

	\begin{proposition}
		\label{prop:toral-character-indices}
		Let $k$ be any field of characteristic different from $p$, let $G$
		be connected reductive with a split maximal torus $T$, and let
		$D\simeq\mu_p^r\subset T$. Put $C=C_G(D)$,
		$L=X^*(T)$, $A=X^*(D)$, and let $\eps:L\to A$ be
		restriction. Set
		\[
			W_\eps=\{w\in W(G,T):\eps\circ w=\eps\},
		\]
		and let $P$ be a Sylow $p$-subgroup of $W_\eps$.
		Then, for every $\chi\in A$,
		\begin{equation}\label{eq:toral-character-cost}
			d_C(\chi)=q(\chi):=\min_{\eps(\lambda)=\chi}|P\lambda|,
			\qquad
			R(C,D)=\min_{\mathcal B\text{ a basis of }A}
			\sum_{\chi\in\mathcal B}q(\chi).
		\end{equation}
	\end{proposition}
	\begin{proof}
		Let $N_p$ be the inverse image of $P$ in $N_C(T)$ under
		$N_C(T)\to N_C(T)/T=W_\eps$. If $\rho:C\to\GL(V)$ is a representation
		on which $D$ acts by $\chi$, then the $T$-weights of $\rho$ lie in
		$\eps^{-1}(\chi)$ and have constant multiplicity on each $P$-orbit.
		The $P$-orbits in $\eps^{-1}(\chi)$ have $p$-power sizes, so their
		minimum $q(\chi)$ divides each orbit size and hence $\dim V$.
		Thus $q(\chi)\mid d_C(\chi)$.

		For the reverse divisibility, choose $\lambda\in\eps^{-1}(\chi)$ with
		$|P\lambda|=q(\chi)$. Let $\lambda^+$ be the dominant weight in $W(G,T)\lambda$.
		In the simple $G$-module of highest weight $\lambda^+$, the $\lambda$-weight
		space is a Weyl translate of the highest-weight line \cite[Theorem~22.2]{milne2017algebraic}.
		Its $N_p$-translates are the weight lines indexed by $P\lambda$.
		Their direct sum is an $N_p$-module $U$ of dimension $q(\chi)$
		on which $D$ acts by $\chi$.

		Let $\xi$ be a generic $C/D$-torsor over $F$, with $\chi$-Brauer class
		$\beta$. A maximal $F$-torus in the twist of $(C/D)^\circ$ by $\xi$
		gives a reduction of $\xi$ to $N_{C/D}(T/D)=N_C(T)/D$
		\cite[Lemma~5.1 and Theorem~5.2]{chernousov2008reduction}. Since $[W_\eps:P]$ is prime to $p$,
		Lemma~\ref{lem:weyl}(i) gives a further reduction to $N_p/D$ over
		an extension $F'/F$ of degree prime to $p$. The $p$-power index
		$d_C(\chi)$ of $\beta$ is unchanged over $F'$. Applying the index theorem
		\cite[Theorem~6.1(1)]{merkurjev-survey} to the reduced torsor and $U$
		gives $d_C(\chi)=\operatorname{ind}(\beta_{F'})\mid\dim U=q(\chi)$.
		The formula for $R(C,D)$ follows from \eqref{eq:R-definition}.
	\end{proof}
	
	For lower bounds, one may replace the Sylow $p$-subgroup $P\subset W_{\eps}$ by any $p$-subgroup $S\subset W_{\eps}$ and bound its orbits instead as follows.
	
	\begin{corollary}\label{cor:graded-orbits}
		Let $D, A=X^*(D)$, $L=X^*(T)$ and $\eps:L\to A$ be
		as in Proposition~\ref{prop:toral-character-indices}, and put $d=\dim_{\F_p}A$.
		Suppose $S\subset W_{\eps}$ is a $p$-group. If $|S\lambda|\ge c$ whenever $\eps(\lambda)\ne0$, then
		$R(C,D)\ge dc$.
	\end{corollary}
	\begin{proof}
		Choose a Sylow $p$-subgroup $P$ of $W_\eps$ containing $S$. Since
		$S\lambda\subset P\lambda$, Proposition~\ref{prop:toral-character-indices}
		gives $d_C(\chi)\ge c$ for every nonzero $\chi\in A$.
		Summing over a basis gives $R(C,D)\ge dc$.
	\end{proof}

	\subsection{A conjectural formula for essential $p$-dimension}
	
	\begin{definition}\label{def:minimal-centralizer}
		Let $G$ be a smooth linear algebraic $k$-group such that $G^{\circ}$ is reductive, and let
		$D \subset G$ be an elementary $p$-subgroup. The centralizer $C_G(D)$ is
		\emph{minimal $p$-surjective in $G$} if $C_G(D)\subset G$ is
		$p$-surjective and no $k$-defined elementary $p$-subgroup
		$D'\supsetneq D$ has $p$-surjective centralizer in $G$.
	\end{definition}
	
	The computations in this paper all support the following conjectural formula for essential $p$-dimension, which we plan to explore in future work.
	
	\begin{conjecture}\label{conj:main}
		Let $k$ be $p$-closed of characteristic different from $p$, and let
		$G$ be a reductive $k$-group, admitting an anisotropic torsor
		over a $p$-closed extension. Let 
		$C=C_G(D)\to G$ be a minimal $p$-surjective centralizer. Then
		\begin{equation}\label{eq:conjecture}
			\ed_k(G;p)=R(C,D)-\dim C.
		\end{equation}
	\end{conjecture}

\section{Preliminaries on Hermitian forms}

%Short summary of what is included in this section

\subsection{Hermitian decompositions and their parameter spaces}
\label{sec:hermitian-descent}
We start by recalling some consequences of the theory of
hermitian forms from \cite{boi, knus-book}. We use the notation of \cite{boi} and 
assume $\Char(k)\ne2$.

\begin{lemma}\label{lem:hermitian-blocks}
    Let $(D,\sigma)$ be a finite-dimensional division $k$-algebra with
    involution such that $Z(D)^\sigma=k$. Let $M$ be a nonzero
    finite-dimensional right $D$-module with a nondegenerate
    $\epsilon$-hermitian form $h$ over $(D,\sigma)$, where $\epsilon=\pm1$;
    thus
    \[
    h(xa,yb)=\sigma(a)h(x,y)b,\qquad
    h(y,x)=\epsilon\,\sigma(h(x,y)).
    \]
    Put
    \[
    (A,\tau)=(\End_D(M),\ad_h),\qquad \delta=\deg D.
    \]
    Suppose $\deg A=n=qm$ and $\delta\mid q$, with $q$ even if
    $D=k$, $\sigma=\mathrm{id}$, and $\epsilon=-1$.
    Then there exist pairwise orthogonal idempotents $e_1,\ldots,e_m\in A$
    of reduced rank $q$ such that $\tau(e_i)=e_i$ and $\sum_i e_i=1$.
\end{lemma}
\begin{proof}
    By \cite[Proposition~6.2.4]{knus-book}, $h$ admits an orthogonal basis
    except in the ordinary alternating case $D=k$, $\sigma=\mathrm{id}$,
    $\epsilon=-1$, when it is an orthogonal sum of symplectic planes.
    Grouping $q/\delta$ orthogonal basis elements, or $q/2$ symplectic planes in the alternating
    case, gives an orthogonal decomposition
    \[
    M=M_1\perp\cdots\perp M_m,\qquad \dim_D M_i=q/\delta.
    \]
    Let $e_i$ act as the identity on $M_i$ and as zero on every other
    summand; then $e_i^2=e_i$, $e_ie_j=0$ for $i\ne j$, and $\sum_i e_i=1$.
    Orthogonality gives $h(e_ix,y)=h(x,e_iy)$, so $\tau(e_i)=e_i$, and
    each $e_i$ has reduced rank $\delta\dim_D M_i=q$.
\end{proof}

\begin{remark}\label{rem:split-unitary-blocks}
    An analogue of Lemma~\ref{lem:hermitian-blocks} holds in the split
    unitary case. Let $(A,\tau)$ be a central simple algebra with unitary involution over $k$ such that $Z(A)=k\times k$,
    as in \cite[\S2.B]{boi}.
    By \cite[Proposition~2.14]{boi}, it is isomorphic to
    $A_0\times A_0^{\mathrm{op}}$ with the exchange involution, for some
    central simple $k$-algebra $A_0$.
    Suppose $\deg A_0=qm$ and $\ind(A_0)\mid q$.
    Write $A_0=\End_D(M)$ with $D$ a division algebra and decompose $M$
    into $m$ $D$-subspaces of dimension $q/\deg D$.
    Their projections $e_i$ give pairwise orthogonal self-adjoint
    idempotents $(e_i,e_i^{\mathrm{op}})$ of reduced rank $q$ and sum
    one in $(A,\tau)$.
\end{remark}

\begin{lemma}\label{lem:decomposition-variety}
    Let $n=qm$, where $q$ is even, and put $V=k^n$. Consider either case:
    \begin{enumerate}[label=(\roman*)]
        \item $G$ is split $\PGSp_n$ or $\PSO_n$, and $V$ has the form
        defining $G$. Choose pairwise orthogonal self-adjoint idempotents
        $p_1,\ldots,p_m\in\End(V)$ of rank $q$ with sum one.
        The group $G$ acts on $\End(V)^m$ by conjugation.
        \item $G=\PGL_n\rtimes\mu_2$, where $-1\in\mu_2$ acts by
        $g\mapsto(g^{-1})^t$. Choose pairwise orthogonal idempotents
        $p_1,\ldots,p_m\in\End(V)^m$ of rank $q$ with sum one.
        The group $\PGL_n$ acts by conjugation, and $-1\in\mu_2$ sends
        $(p_i)_{i=1}^m$ to its transpose $(p_i^t)_{i=1}^m$.
    \end{enumerate}
    Let $K\subset G$ be the stabilizer of $(p_1,\ldots,p_m)$.
    For every extension $F/k$ and every $G$-torsor $\xi$, let $(A,\tau)$
    be its associated algebra with involution, with its trivial
    discriminant in the orthogonal case. In case~(ii), $A$ has degree $n$
    over a quadratic \'etale $F$-algebra and $\tau$ is unitary.
    There is a natural bijection between ${}_\xi(G/K)(F)$ and the
    ordered $m$-tuples of pairwise orthogonal self-adjoint idempotents
    in $(A,\tau)$ of reduced rank $q$ with sum one. In particular, $\xi$
    admits a reduction to $K$ if and only if such a tuple exists.
\end{lemma}
\begin{proof}
    Let $X$ be the variety of tuples specified in the relevant case,
    put $V_i=p_iV$, and let $F_s$ be a separable closure of $F$.
    For $(e_i)_{i=1}^m\in X(F_s)$, the relations $\sum_i e_i=1$ and $e_ie_j=0$
    for $i\ne j$ give $V_{F_s}=\bigoplus_i e_iV_{F_s}$.
    We construct $g\in G(F_s)$ sending $(p_i)_{i=1}^m$ to $(e_i)_{i=1}^m$.
    In case~(i), self-adjointness makes this sum orthogonal, with
    nondegenerate summands. Since corresponding summands have the same
    dimension and type, choose isometries $(V_i)_{F_s}\to e_iV_{F_s}$
    and take their direct sum $g$. In the orthogonal case, if
    $\det g=-1$, compose $g$ with a
    reflection on $(V_1)_{F_s}$, extended by the identity on the other
    summands (such a reflection exists because $(V_1)_{F_s}$ is
    nondegenerate). The reflection fixes every $p_i$ and changes the sign of
    $\det g$. In case~(ii), arbitrary linear isomorphisms
    $(V_i)_{F_s}\to e_iV_{F_s}$ give the required $g$.
    Thus $G(F_s)$ acts transitively on $X(F_s)$, and the orbit map
    \[
     gK\longmapsto g\cdot(p_i)_{i=1}^m
    \]
    identifies $(G/K)(F_s)$ with $X(F_s)$.
    
    For descent, let $(A_0,\sigma)$ be $\End(V_{F_s})$ with its adjoint
    involution in case~(i). In case~(ii), take
    $A_0=\End(V_{F_s})\times\End(V_{F_s})^{\mathrm{op}}$ with the exchange
    involution $\sigma(a,b^{\mathrm{op}})=(b,a^{\mathrm{op}})$.
    Let $(e_i)_{i=1}^m\in {}_{\zeta}X(F_s)$ be a tuple of pairwise orthogonal self-adjoint idempotents. Put $\widetilde e_i=e_i$ in case~(i) and
    $\widetilde e_i=(e_i,e_i^{\mathrm{op}})\in A_0$ in case~(ii).
    %The group $\PGL_n$ acts by conjugation on both factors, and $-1\in\mu_2$ acts by $(a,b^{\mathrm{op}})\mapsto(b^t,(a^t)^{\mathrm{op}})$.
    %This automorphism conjugates $\Int(g)$ to $\Int((g^{-1})^t)$ and induces the stated transpose action on tuples.
    %
    Set $\Gamma=\operatorname{Gal}(F_s/F)$ and choose a cocycle
    $c_\gamma\in Z^1(\Gamma,G(F_s))$ representing $\xi$ so that $(A,\tau)$ is the fixed
    algebra with involution under the action
    $\gamma*a=c_\gamma\cdot\gamma(a)$ on $(A_0,\sigma)$;
    see \cite[\S29.D and \S29.F]{boi}.
    The tuple $(\widetilde e_i)_{i=1}^m$ descends to ${}_{\zeta}X(F) = {}_{\zeta}(G/K)(F)$ precisely when
    \[
     c_\gamma\cdot\gamma(\widetilde e_i)=\widetilde e_i
     \quad\text{for every }\gamma\in\Gamma\text{ and }1\le i\le m.
    \]
    This is equivalent to $\tilde{e_i}\in A$ for all $1\leq i \leq m$. Therefore taking fixed
    points gives the asserted bijection. Finally, an $F$-point of
    ${}_\xi(G/K)$ is equivalent to a reduction of $\xi$ to $K$.
\end{proof}

\subsection{Scalar commutants}
Recall that the \emph{commutant} of matrices $X_1,\ldots,X_r\in M_n(k)$
is the $k$-algebra
\begin{equation}\label{def:commutant}
\{Y\in M_n(k):YX_i=X_iY\text{ for every }1\le i\le r\}.
\end{equation}
We say that a commutant $k$-algebra is \emph{scalar} if it equals $kI_n$.

\Needspace{10\baselineskip}
\begin{lemma}\label{lem:commutants}
Let $k$ be algebraically closed with $\Char(k)\ne2$, and let $\sigma$
be an orthogonal or symplectic involution on $M_n(k)$.
\begin{enumerate}[label=(\roman*)]
\item If $\sigma$ is orthogonal and $n\ge2$, there exist two matrices
in $\GL_n(k)$ fixed by $\sigma$ with scalar common commutant.
The same holds if $\sigma$ is symplectic and $n\ge8$.
\item If $\sigma$ is symplectic and $n=4$, there exist four matrices
in $\GL_n(k)$ fixed by $\sigma$ with scalar common commutant.
\end{enumerate}
Every invertible matrix $A$ fixed by $\sigma$ has the form
$A=\sigma(X)X$ for some $X\in\GL_n(k)$.
\end{lemma}
\begin{proof}
Write $\sigma(Y)=S^{-1}Y^tS$, where $S$ is some nonsingular symmetric or
alternating according to the type of $\sigma$. The assertions are invariant under
change of basis. Since all nonsingular forms of a fixed dimension
and type over $k$ are congruent, we may choose $S$ freely in each
case of the proof.

For the orthogonal case in (i), take $S=I_n$. Choose a diagonal
matrix $A_0$ with distinct eigenvalues and a symmetric matrix $B_0$
with every off-diagonal entry nonzero. A matrix commuting with $A_0$
is diagonal, and commutation with $B_0$ forces its diagonal entries
to agree. Choose $\alpha,\beta\in k$ such that
$A=A_0+\alpha I_n$ and $B=B_0+\beta I_n$ are invertible.
Both are fixed by $\sigma$, and adding these scalar matrices does
not change their common commutant.

For the symplectic case, write $n=2s$ for some $s\geq 1$ and take
$S=\diag(J,\ldots,J)$, where
$J=\left(\begin{smallmatrix}0&1\\-1&0\end{smallmatrix}\right)$.
Put
\[
 U=\begin{pmatrix}1&0\\0&-1\end{pmatrix},\qquad
 V=\begin{pmatrix}0&1\\1&0\end{pmatrix}.
\]
A matrix commuting with $U$ is diagonal, and commutation with $V$
forces its diagonal entries to agree. Thus $U$ and $V$ have scalar
common commutant. For $s\ge4$, put
\[
 A_0=\diag(\lambda_1I_2,\ldots,\lambda_sI_2)
\]
with distinct nonzero $\lambda_i$. Define $B_0$ by its $2\times2$
blocks as follows:
\[
 (B_0)_{1j}=I_2\quad(2\le j\le s),\qquad
 (B_0)_{23}=U,\qquad (B_0)_{24}=V.
\]
Set all remaining blocks on or above the diagonal to zero, and set
$(B_0)_{ji}=J^{-1}(B_0)_{ij}^tJ$ for $i<j$. Then $\sigma(B_0)=B_0$.
A matrix $Z$ commuting with $A_0$ can be written in block-diagonal form 
$Z=\diag(Z_1,\ldots,Z_s)$ for some $s$ $2\times 2$ matrices. If $Z$ also commutes with $B_0$, the
$(1,j)$-blocks give $Z_1=Z_j$ for every $j$, while the $(2,3)$-
and $(2,4)$-blocks force this common block to commute with $U$ and $V$.
Hence $Z$ is scalar. Choose $\beta\in k$ such that
$B=B_0+\beta I_n$ is invertible. This preserves both self-adjointness
and the common commutant with $A_0$.

For (ii), take $S=\diag(J,J)$ and put
\[
 A_0=\diag(I_2,2I_2),\quad
 A_1=\begin{pmatrix}0&I_2\\I_2&0\end{pmatrix},\quad
 A_2=\begin{pmatrix}0&U\\-U&0\end{pmatrix},\quad
 A_3=\begin{pmatrix}0&V\\-V&0\end{pmatrix}.
\]
These matrices are fixed by $\sigma$ and are invertible: $A_0$ is
invertible since $\Char(k)\ne2$, and
$A_1^2=I_4$, $A_2^2=A_3^2=-I_4$.
A matrix commuting with $A_0$ has the form $\diag(Z_1,Z_2)$.
Commutation with $A_1$ gives $Z_1=Z_2$, and commutation with $A_2$
and $A_3$ forces this common block to commute with $U$ and $V$, hence
to be scalar.

Finally, since $k$ is algebraically closed,
\cite[(29.24) and (29.26)]{boi} give $A=u\sigma(u)$ for every invertible
$\sigma$-fixed matrix $A$ and some $u\in\GL_n(k)$.
Taking $X=\sigma(u)$ proves the last assertion.
\end{proof}

	\begin{lemma}\label{lem:quadratic-maps}
		Let $k$ be algebraically closed with $\Char(k)\ne2$.
		\begin{enumerate}[label=(\roman*)]
			\item Let $E,V$ be nondegenerate quadratic spaces with
			$0<\dim E\le\dim V$. For general $X\in \Hom_k(E,V)$, we have 
			$\ker X = 0$ and $U=\operatorname{im}X$ is nondegenerate. Put
			\[
			L_X=\{(g,h)\in\SO(V)\times\SO(E):gX=Xh\}.
			\]
			Then $L_X\subset\SO(U)\times\SO(U^\perp)\times\SO(E)$,
			and the homomorphism
			\[
			L_X\longrightarrow\SO(U)\times\SO(E),
			\qquad (g,h)\longmapsto(g|_U,h),
			\]
			has finite image.
			\item Let $M$ be a vector space and $N$ a nondegenerate quadratic
			space with $\dim N=\dim M$. Let $F\subset\GL(M)(k)$ be a finite subgroup. Write $b_N$ for
			the symmetric form on $N$. For a general linear isomorphism
			$Y:M\to N$, every element of $F$ preserving
			the pullback form $Y^*b_N$ equals $I$ or $-I$.
		\end{enumerate}
	\end{lemma}
	\begin{proof}
		For (i), let $X^*:V\to E$ be the adjoint of $X$ with respect to the given forms.
		The condition that $X^*X$ have distinct nonzero eigenvalues is
		open and nonempty. It implies that $X$ is injective and $U$ is
		nondegenerate. For $(g,h)\in L_X$, orthogonality gives
		\[
		X^*X=(gX)^*(gX)=(Xh)^*(Xh)=h^{-1}(X^*X)h.
		\]
		Also $g|_U=XhX^{-1}$, so $g|_U$ and $g|_{U^\perp}$ have
		determinant one.
		The eigenspaces of $X^*X$ are mutually orthogonal lines, so $h$
		acts on each by a sign. Hence the displayed homomorphism has finite image.

		For (ii), fix $f\in F\setminus\{I,-I\}$.
		The images of $f-I$ and $f+I$ are nonzero, so their annihilators
		are proper subspaces of $M^*$. Choose $\ell\in M^*$ such that
		$\ker\ell$ contains neither image. Then $\ell\circ f\ne\ell,-\ell$,
		and hence $(\ell\circ f)^2\ne\ell^2$. Thus $f$ does not preserve
		the quadratic form $\ell^2$.
		The symmetric forms fixed by $f$ therefore form a proper linear
		subspace of the space of symmetric forms. A general nondegenerate form avoids the finite union
		of these subspaces. Every nondegenerate symmetric form on $M$
		is a pullback of $b_N$, so a general $Y$ has the asserted property.
	\end{proof}

	\begin{corollary}\label{cor:equal-dimensional-stabilizers}
		Let $k$ be algebraically closed with $\Char(k)\ne2$, and let $E,V$
		be nondegenerate quadratic spaces of the same positive dimension.
		The action of $\SO(V)\times\SO(E)$ on $\Hom(E,V)$ given by
		$(g,h)\cdot X=gXh^{-1}$ has finite \'etale stabilizer in general position.
	\end{corollary}
	\begin{proof}
		By Lemma~\ref{lem:quadratic-maps}(i), a general $X$ is injective,
		so $U=\operatorname{im}X=V$. The homomorphism in that lemma is then
		the inclusion of the stabilizer into $\SO(V)\times\SO(E)$.
		Since its image is finite, the stabilizer is finite.
		The proof of the lemma embeds this stabilizer in the diagonal sign group
		$\mu_2^{\dim E}$, so it is \'etale.
	\end{proof}

\section{Adjoint groups of type \texorpdfstring{$C$}{C} and \texorpdfstring{$D$}{D}: the general case}\label{sec:classical}

Throughout this section, assume $\Char(k)\ne2$. Let $n\ge6$ be even
and let $G=\PGSp_n$ or $\PSO_n$. Write $\ell=n/2$ for the rank of $G$.
The character lattice of the standard diagonal tori in both
$\PGSp_n$ and $\PSO_n$ is
\begin{equation}\label{eq:classical-lattice}
 L=\{\lambda\in\Z^\ell:\textstyle\sum_i\lambda_i\text{ even}\}.
\end{equation}
The roots are of the form $\pm e_i\pm e_j$ for $i\ne j$, together with $\pm2e_i$
in type $C$. All coordinate sign changes are
allowed in type $C$, while only the even sign changes are allowed in type $D$; see \cite[Chapter~VI, Plates~III and~IV, (X)]{bourbaki2002lie}.

\begin{lemma}\label{lem:block-sign-centralizer}
Let $n=qm$, where $q$ is even and $m\ge3$,
and let $G=\PGSp_n$ or $\PSO_n$. Let $V$ be the split $n$-dimensional symplectic or quadratic space defining $G$, respectively. Choose an orthogonal decomposition
$V=V_1\perp\cdots\perp V_m$ of $V$ into split
$q$-dimensional subspaces. Let $D\subset G$ be the image of
\[
 \{\diag(\eps_1 I_{V_1},\ldots,\eps_m I_{V_m}):\eps_i\in\mu_2\}.
\]
Then $D\simeq\mu_2^{m-1}$ and
\[
 C_G(D)=
 \begin{cases}
 \Sp_q^m/\Delta\mu_2,&G=\PGSp_n,\\[2pt]
 \ker(\OO_q^m\xrightarrow{\prod\det}\mu_2)/\Delta\mu_2,
                                      &G=\PSO_n.
 \end{cases}
\]
Here $\Delta\mu_2$ is the image of the diagonal inclusion of $\mu_2$ into the center.
Moreover, $C_G(D)$ admits an anisotropic torsor over some $2$-closed
extension of $k$.
\end{lemma}
\begin{proof}
The kernel of the map defining $D$ is $\Delta\mu_2$, so
$D\simeq\mu_2^{m-1}$. For each $1\leq i\leq m$, let $s_i:V\to V$ be the isometry acting as $-I$ on $V_i$ and as the identity on the other summands. The projective classes of the $s_i$'s generate $D$. The displayed block groups are smooth, and $D$ is of multiplicative type, so it suffices to compute the centralizer on $\overline{k}$-points by \cite[Corollary 13.11(b)]{milne2017algebraic}.
Lift an element of $C_G(D)(\kbar)$ to an isometry $g$ of $V$,
proper in the orthogonal case. Then $gs_ig^{-1}=\pm s_i$.
The $(-1)$-eigenspaces of $s_i$ and $-s_i$ have dimensions $q$ and
$(m-1)q$, respectively. Since $m\ge3$, these dimensions differ, so
the minus sign is impossible. Thus $g$ preserves every $V_i$.
Conversely, every such isometry centralizes the $s_i$.
Quotienting these block diagonal isometries by $\Delta\mu_2$
gives the asserted formulas.

For anisotropy, choose a split maximal torus $T$ compatible with the
decomposition of $V$. In the symplectic case, take $D'=T[2]$. No root lies
in $2X^*(T)$, so $D'$ is root-free. The Weyl element $-1$ fixes it pointwise and has
no nonzero fixed vector in $X^*(T)_{\Q}$. In the orthogonal case,
refine the decomposition into hyperbolic planes and let $D'$ be the
group of projective signs on these planes. Then $D\subset D'$,
every root $\pm e_i\pm e_j$ is nontrivial on $D'$, and the even
coordinate sign changes fix $D'$ pointwise and have no nonzero
fixed vector in $X^*(T)_{\Q}$ because $n/2\ge3$. Therefore 
Lemma~\ref{lem:root-free-enlargement} gives the existence of anisotropic torsors in both cases.
\end{proof}

Write $n=qm$, where $q=2^{v_2(n)}$, and assume $m\ge3$.
Choose an orthogonal decomposition
$V=V_1\perp\cdots\perp V_m$ into split $q$-dimensional subspaces,
and let $D$ be the projective block sign subgroup of
Lemma~\ref{lem:block-sign-centralizer}. Its centralizers in the two types are
\begin{equation}\label{eq:star-groups}
 K_C=\Sp_q^m/\Delta\mu_2,\qquad
 K_D=\ker[\OO_q^m\xrightarrow{\prod\det}\mu_2]/\Delta\mu_2.
\end{equation}
Their dimensions are $mq(q+1)/2$ and $mq(q-1)/2$, respectively.

\begin{lemma}\label{lem:odd-reduction}
For every extension $F/k$, the maps
\[
 H^1(F,K_C)\longrightarrow H^1(F,\PGSp_n),\qquad
 H^1(F,K_D)\longrightarrow H^1(F,\PSO_n)
\]
are surjective.
\end{lemma}
\begin{proof}
Let $K=K_C$ or $K_D$, according to $G$, and let
$\xi\in H^1(F,G)$ be represented by $(A,\tau)$. Let $D$ be the central division
$F$-algebra Brauer-equivalent to $A$, and put
$\delta=\deg D=\operatorname{ind}(A)$.
Since $\tau$ is of the first kind, $\delta$ is a power of two by
\cite[Corollary~2.8(2)]{boi}. As $\delta\mid\deg A=n$ and
$q=2^{v_2(n)}$, we have $\delta\mid q$.

By \cite[Theorems~3.1 and~4.2]{boi}, choose an involution $\sigma$
of the first kind on $D$ and a nondegenerate $\epsilon$-hermitian form
$h$ on a finite-dimensional right $D$-module $M$, where
$\epsilon=\pm1$, such that
\[
 (A,\tau)\simeq(\End_D(M),\ad_h).
\]
Since $\deg D\mid q$ and $q$ is even, Lemma~\ref{lem:hermitian-blocks}
gives pairwise orthogonal $\tau$-fixed idempotents
$e_1,\ldots,e_m\in A$, each of reduced rank $q$, with $\sum_i e_i=1$.
The common stabilizer of the orthogonal projections onto
$V_1,\ldots,V_m$ is $K$. Lemma~\ref{lem:decomposition-variety}
therefore gives a reduction of $\xi$ to $K$.
\end{proof}

\begin{proposition}\label{prop:odd-classical}
Assume $n= qm$, where $q = 2^{v_2(n)}$ and $m\ge3$ is odd. Then
\[
 \ed_k(\PSO_{n};2)=\ed_k(\PSO_{n})
       =\frac{m-2}{2}q^2+\frac{qm}{2}.
\]
If $q\ge8$, or $q=4$ and $m\ge5$,
\[
 \ed_k(\PGSp_{n};2)=\ed_k(\PGSp_{n})
       =\frac{m-2}{2}q^2-\frac{qm}{2}.
\]
\end{proposition}
\begin{proof}
Let $D$ be the subgroup of Lemma~\ref{lem:block-sign-centralizer}
and put $K=C_G(D)$, so $K=K_C$ or $K_D$, according to the type of $G$.
Choose a standard diagonal torus $T$ compatible with the decomposition
$V=V_1\perp\cdots\perp V_m$. Put $h=q/2$, so the $\ell=hm$
coordinates of $X^*(T)\cong \bZ^{\ell}$ are partitioned into $m$ blocks of size $h$:
$$\{1,\dots,\ell\} = \cB_1\cup \dots \cup \cB_m$$
The description of $D$ allows us to identify
\[
X^*(D) =\{b\in\F_2^m:\textstyle\sum_i b_i=0\}.
\]
The restriction map is given by
\[
 \eps:L\twoheadrightarrow X^*(D),\qquad
 \eps(\lambda)_i=\sum_{j\in\cB_i}\lambda_j\pmod2.
\]
For each $1\leq i\leq m$, let $\sigma_i\in S$ cyclically permute $\cB_i$ and fix all other coordinates. Let $S\subset W(G,T)$ be generated by
the permutations $\sigma_i$ and all allowed coordinate sign changes. Since $h$
is a power of two, $S$ is a $2$-group, and $\eps\circ s=\eps$ for
every $s\in S$. For $\lambda\in L$, define its \emph{parity support} in
block $i$ to be $$P_i(\lambda)=\{j\in\cB_i:\lambda_j\text{ is odd}\}.$$
If $\eps(\lambda)\ne0$, at least two of the sets $P_i(\lambda)$ have odd cardinality.
Every nontrivial subgroup of $\langle\sigma_i\rangle$ has orbits of even
size in $\cB_i$, so  $|P_i(\lambda)|$ being odd  implies $P_i(\lambda)$ has trivial
$\langle \sigma_i\rangle$-stabilizer and hence $h$ distinct $\langle \sigma_i\rangle$-translates (here the $\langle \sigma_i\rangle$-stabilizer is the group of permutations $\sigma\in \langle \sigma_i\rangle$ such that $\sigma P_i(\lambda)= P_i(\sigma \lambda)= P_i(\lambda)$). Since the $\sigma_i$
act on separate blocks, varying the cycles in two such blocks gives
at least $h^2$ distinct tuples $(P_1(s\lambda),\ldots,P_m(s\lambda))$, $s\in S$.
Sign changes preserve these tuples, and each vector $s\lambda$ realizing such a
tuple has at least two nonzero coordinates. Since $\ell\geq 3$, $S$ contains elements that change the signs of two nonzero coordinates of $s\lambda$ independently (we can change the sign of a third coordinate when necessary so that an even
number of signs is changed). This gives four distinct vectors realizing each such tuple.
Thus $|S\lambda|\ge4h^2=q^2$, and Corollary~\ref{cor:graded-orbits} yields
\[
 R(K,D)\ge(m-1)q^2.
\]
By Lemma~\ref{lem:block-sign-centralizer}, $K$ admits an anisotropic
torsor over a $2$-closed extension. Thus \eqref{eq:lower_R(C,A)} gives
\begin{equation}\label{eq:star-lower}
 \ed_k(G;2)\ge\ed_k(K;2)\ge R(K,D)-\dim K
                         \ge(m-1)q^2-\dim K.
\end{equation}
For the upper bound, we use the following $K$-representation
\[
W=\bigoplus_{j=2}^{m}\Hom(V_1,V_j),\qquad \dim W=(m-1)q^2.
\]
Let $b_i$ denote the given form on $V_i$. For $X:V_i\to V_j$, define
its adjoint $X^\ast:V_j\to V_i$ by
\begin{equation}\label{eq:def_of_adjoint}
b_j(Xu,v)=b_i(u,X^\ast v).
\end{equation}
Adjunction reverses composition.

Let $X=(X_j)_{j=2}^m\in W(\kbar)$ be in general position, and let
$[g_1,\ldots,g_m]\in K(\kbar)$ stabilize $X$.
Since the $g_i$ are isometries, $g_i^\ast=g_i^{-1}$.
Each $X_j$ is invertible, so $[g_1,\ldots,g_m]$ stabilizing $X$ implies
\begin{equation}\label{eq:commutation_relation}
g_j=X_jg_1X_j^{-1},\qquad
g_1(X_j^\ast X_j)=(X_j^\ast X_j)g_1.
\qquad j=2,\ldots,m,
\end{equation}
Here the second equality follows by taking adjoints of the first equation.
Thus $g_1$ belongs to the common commutant of the self-adjoint operators
$X_j^\ast X_j$. By Lemma~\ref{lem:commutants}(i)--(ii) and the openness
of the scalar-commutant condition, this commutant consists of scalar
matrices for $X$ in general position in the ranges of the proposition.
Hence $g_1$ is scalar and, being an isometry, equals $\eps I_{V_1}$
with $\eps=\pm1$. Scalar maps commute with each $X_j$, so
$g_j=X_j(\eps I_{V_1})X_j^{-1}=\eps I_{V_j}$ for every $j$.
Therefore $(g_1,\ldots,g_m)\in\Delta\mu_2$, and its class in $K$ is trivial. Thus $\Stab_{K}(X)(\overline{k}) = 1$. Using the fact that the equations \eqref{eq:commutation_relation} are linear in $g_1,\dots,g_m$, one checks that they cut out the subgroup of scalar matrices scheme-theoretically. Hence $\Stab_K(X)$ is trivial as a scheme.
Therefore $W$ is a generically free $K$-representation of dimension $(m-1)q^2$. Now combining the lower bound with Lemma~\ref{lem:odd-reduction} gives
\[
 (m-1)q^2-\dim K\le\ed_k(G;2)\le\ed_k(G)
       \le\ed_k(K)\le(m-1)q^2-\dim K.
\]
Therefore $\ed_k(G;2)=\ed_k(G)$ and the stated formula follows by substituting $\dim K$.
\end{proof}

\section{Adjoint groups of type \texorpdfstring{$C_6$}{C6}}\label{sec:small}\label{sec:pgsp12}
	Throughout this section assume $\Char(k)\ne2$ and $G=\PGSp_{12}$.
	
\begin{lemma}\label{lem:pgsp12-upper}
	Let $K=\Sp_4^3/\Delta\mu_2$. Then $\ed_k(K)\le7$.
\end{lemma}
\begin{proof}
	Let $V_1,V_2,V_3$ be four-dimensional symplectic spaces.
	The forms on the $V_i$ define the adjoint
	$X^\ast:V_j\to V_i$ of a map $X:V_i\to V_j$ as in \eqref{eq:def_of_adjoint}.
	Consider the $K$-representation
	\[
	W=\Hom(V_1,V_2)\oplus\Hom(V_1,V_3),\qquad \dim W=32,
	\]
	where $[g_1,g_2,g_3]$ sends $(X_2,X_3)$ to
	$(g_2X_2g_1^{-1},g_3X_3g_1^{-1})$.
	
	Put
	\[
	E_0=\{C\in\End(V_1):C^\ast=C,\ \tr(C)=0\},
	\qquad q(C)=\tfrac14\tr(C^2).
	\]
	This is a five-dimensional nondegenerate quadratic space, and
	conjugation gives an isomorphism
	$\PGSp(V_1)\simeq\SO(E_0,q)$ by
	\cite[Corollary~15.17 and Proposition~15.18]{boi}.
	Consider the action of $[g_1,g_2,g_3]\in K$ on $E_0$ by
	$C\mapsto g_1Cg_1^{-1}$. It preserves the pairing
	$\langle C,D\rangle=\tr(CD)$.
	For $X=(X_2,X_3)\in W$, put
	\[
	C_j=C_j(X)=X_j^\ast X_j-\tfrac14\tr(X_j^\ast X_j)I_{V_1},
	\qquad j=2,3.
	\]
	Let $T_X$ be the span of $C_2,C_3$ in $E_0$, and put
	$R_X=T_X^\perp$. Define an open subvariety $W_0\subset W$ by requiring both $X_j$
	to be invertible and the Gram determinant to be nonzero:
	\[
	\langle C_2,C_2\rangle\langle C_3,C_3\rangle
	-\langle C_2,C_3\rangle^2\ne0.
	\]
	The last condition means that $\dim T_X=2$ and the pairing
	restricted to $T_X$ is nondegenerate.
	
	To see that $W_0$ is nonempty, work over $\kbar$. Choose
	$A_2,A_3\in E_0$ with $\langle A_i,A_j\rangle=\delta_{ij}$
	and scalars $a_j$ making $A_j+a_jI$ invertible. Identifying
	each $V_j$ isometrically with $V_1$, Lemma~\ref{lem:commutants}
	gives an invertible $X_j$ such that $X_j^\ast X_j=A_j+a_jI$.
	Then $C_j(X)=A_j$, so $X\in W_0$.
	
	Consider the following subvariety of $W_0\times E_0$:
	\[
	R=\{(X,C)\in W_0\times E_0:
	\langle C,C_j(X)\rangle=0\text{ for }j=2,3\}.
	\]
	Note that $C_2$ and $C_3$ span a nondegenerate rank-two subbundle of $W_0\times E_0\to W_0$ by construction. Therefore the orthogonal complement $R$ is a rank-three vector bundle with fibre $R_X=T_X^\perp$ over $X\in W_0$.
	For $g=[g_1,g_2,g_3]\in K$, set
	\[
	g\cdot(X,C)=(g\cdot X,g_1Cg_1^{-1}).
	\]
	Since $C_j(g\cdot X)=g_1C_j(X)g_1^{-1}$, this action preserves
	$R$ and is linear on its fibres. Thus $R$ is a $K$-equivariant
	vector bundle.
	
	Let $X\in W_0(\kbar)$, and denote its stabilizer in $K_{\kbar}$
	by $K_X$. For $[g_1,g_2,g_3]\in K_X(\kbar)$, we have
	$g_j=X_jg_1X_j^{-1}$ for $j=2,3$.
	The condition $g_j^\ast g_j=I$ is equivalent to
	$g_1C_j(X)=C_j(X)g_1$. Thus projection to $[g_1]$ identifies $K_X$
	with the pointwise stabilizer of $T_X$ in $\SO(E_0,q)$, namely
	$\SO(R_X)$.
	
	Let $\PP(R)\to W_0$ be the projective bundle of lines in the
	fibres of $R$, and consider the fibre product
	\[
	Y=\PP(R)\times_{W_0}R,\qquad \dim Y=32+2+3=37.
	\]
	The fibre over $X$ is $\PP(R_X)\times R_X$. Consider a point
	$([v],w)$ of this fibre with $v,w\in R_X$ spanning a
	nondegenerate plane and $\langle v,w\rangle\ne0$. These
	conditions define a nonempty open subset of $Y$. An element
	$g\in K$ stabilizing $(X,[v],w)$ lies in $K_X=\SO(R_X)$
	and satisfies $gv=\lambda v$ and $gw=w$. Since $g$ preserves
	$q$, we have $\lambda\langle v,w\rangle=\langle v,w\rangle\ne0$.
	Thus $\lambda=1$, and $g$ fixes the plane spanned by $v,w$
	pointwise. Since $\det(g)=1$, it also fixes the
	one-dimensional orthogonal complement. Thus $g=1$. We conclude that $Y$
	is a generically free $K$-variety.
	
	For $X\in W_0$ and $C\in E_0$, define $b_2,b_3$ as the unique
	solution of
	\[
	\sum_{i=2}^3 b_i\langle C_i,C_j\rangle=\langle C,C_j\rangle,
	\qquad j=2,3.
	\]
	The orthogonal projection $\pi_X:E_0\to R_X$ is then given by
	$\pi_X(C)=C-b_2C_2-b_3C_3$.
	By Cramer's rule, the $b_i$ are quotients of polynomials in $X,C$
	by the Gram determinant, which is nonzero on $W_0$ by definition.
	Thus $\pi_X(C)$ is regular in $(X,C)$.
	The projections give a dominant $K$-equivariant rational map
	\[
	W\oplus E_0^{\oplus2}\dashrightarrow Y,\qquad
	(X,C,D)\longmapsto\bigl(X,[\pi_X(C)],\pi_X(D)\bigr).
	\]
	Dominance follows from the surjectivity of each $\pi_X$.
	Thus $Y$ is very versal, hence versal
	\cite[(1.1)]{duncan2015versality}. Since $Y$ is also generically free, \cite[Proposition 3.13]{merkurjev-survey} gives
	\[
	\ed_k(K)\le\dim Y-\dim K=37-30=7.\qedhere
	\]
\end{proof}

    \begin{proposition}\label{prop:pgsp12}
		We have
		\[
		 \ed_k(\PGSp_{12};2)=\ed_k(\PGSp_{12})=7.
		\]
	\end{proposition}
	\begin{proof}
		Lemmas~\ref{lem:odd-reduction} and~\ref{lem:pgsp12-upper} give
		\[
		 \ed_k(G)\le\ed_k(\Sp_4^3/\Delta\mu_2)\le7.
		\]
		Since the semisimple rank of $G$ is $6$, \cite[Theorem~1]{chernousov2006lower} and \eqref{eq:base} give
		\[
		 7\le\ed_{\kbar}(G_{\kbar};2)\le\ed_k(G;2)
		 \le\ed_k(G).\qedhere
		\]
	\end{proof}
    
\section{The half-spin group in dimension twelve}\label{sec:halfspin}
	Throughout this section $\Char(k)\ne2$ and $G=\HSpin_{12}$.
	We will prove $\ed_k(G;2)=6$ by reducing $G$-torsors over $2$-closed fields to a small subgroup $K\subset G$. 
	
	\subsection{The first reduction}\label{sec:full-halfspin-stabilizer}
	Let $W=k^6$ with basis $e_1,\ldots,e_6$, and put $V=W\oplus W^*$
	with the standard quadratic form $q(w+f)=f(w)$.
	The Clifford construction gives a half-spin representation of
	$\Spin(V,q)$ on
	\[
	 M=\Lambda^{\mathrm{even}}W=\bigoplus_{i\ge0}\Lambda^{2i}W;
	\]
	see \cite[Proposition~8.3]{boi}.
	We identify $G$ with the image of $\Spin(V,q)$ in $\GL(M)$ and put
	$v=1+e_1\wedge\cdots\wedge e_6\in M$.
	Set $\delta=\diag(-1,1,-1,1,-1,1)$ and write
	$\theta(g)=\delta(g^{-1})^t\delta^{-1}$ for the corresponding
	involution of $\SL(W)$. The following lemma is due to Garibaldi \cite{garibaldi2009invariants}.
	
	\begin{lemma}\label{lem:halfspin-stabilizer}
		The orbit of $[v]$ is open in $\PP(M)$, and its stabilizer is
		\begin{equation}\label{eq:halfspin-stabilizer}
		 H=(\SL(W)/\mu_2)\rtimes\mu_4,
		\end{equation}
		where $\mu_4$ acts through the square map $\mu_4\to\mu_2$ and the
		involution $\theta$. The inclusion $H\to G$ is
		$2$-surjective.
	\end{lemma}
	\begin{proof}
		By \cite[Example~17.12, pp.~51--52]{garibaldi2009invariants},
		the orbit of $[v]$ is open
		and its stabilizer in $\Spin(V,q)$ is $\SL(W)\rtimes\mu_4$,
		with the stated action. Here $g\in\SL(W)$ sends
		$w_1\wedge\cdots\wedge w_{2i}$ to
		$gw_1\wedge\cdots\wedge gw_{2i}$.
		The kernel of $\Spin(V,q)\to G$ is the central
		$\mu_2\subset\SL(W)$ generated by $-I_W$, giving
		\eqref{eq:halfspin-stabilizer}.
		Finally, $2$-closed fields are infinite, so Lemma~\ref{lem:intrinsic} gives $2$-surjectivity of $H\to G$.
	\end{proof}
	
	\subsection{The second reduction}
	Put $U_i=\langle e_{2i-1},e_{2i}\rangle$ for $i=1,2,3$, and let
	$p_i\in\End(W)$ be the projections onto the three factors of
	$W=U_1\oplus U_2\oplus U_3$.
	
	\begin{lemma}\label{lem:halfspin-reduction}
		Let
		\[
		 B=\{(g_1,g_2,g_3)\in\textstyle\prod_{i=1}^3\GL(U_i):
		             \prod_{i=1}^3\det(g_i)=1\}/\Delta\mu_2,
		 \qquad K=B\rtimes\mu_4\subset H.
		\]
		Then $K\to H$ is $2$-surjective.
	\end{lemma}
	\begin{proof}
		Let $\Gamma=\PGL(W)\rtimes\mu_2$ be the group in
		Lemma~\ref{lem:decomposition-variety}(ii).
		Define $\rho:H\to\Gamma$ by combining the adjoint homomorphism
		$\SL(W)/\mu_2\to\PGL(W)$ with the homomorphism $\mu_4\to\Gamma$
		sending a generator of $\mu_4(\kbar)$ to $([\delta],-1)$.
		They are compatible since conjugation by $([\delta],-1)$ sends
		$[g]$ to $[\theta(g)]$.
		Let $Q\subset\Gamma$ be the stabilizer of $(p_1,p_2,p_3)$.
		Since $\delta p_i^t\delta^{-1}=p_i$ for every $i$, the $\mu_4$-factor fixes the ordered triple. The stabilizer of $(p_1,p_2,p_3)$ in $\mathrm{SL}(W)/\mu_2$ is $B$ because commuting with all three projections is equivalent to preserving each summand $U_i$. Thus we have $\rho^{-1}(Q)=B\rtimes\mu_4=K$. Surjectivity of $\rho$ gives the isomorphism $H/K\cong \Gamma/Q$.
		
		Let $F/k$ be $2$-closed and $\xi\in H^1(F,H)$.
		Write $(A,\tau)$ for the unitary algebra associated to $\rho_*(\xi)$,
		with quadratic \'etale center $L/F$.
		By Lemma~\ref{lem:decomposition-variety}, $\xi$ reduces to $K$ if
		and only if $A$ has three pairwise orthogonal $\tau$-fixed idempotents
		of reduced rank two with sum one.
		Every field factor of $L$ is $2$-closed, so the index of $A$ on
		each factor is a power of two dividing six, hence divides two.
		Therefore Lemma~\ref{lem:hermitian-blocks} and
		Remark~\ref{rem:split-unitary-blocks} provide the required idempotents.
	\end{proof}
	
	\begin{lemma}\label{lem:halfspin-upper}
		We have $\ed_k(K;2)\le6$.
	\end{lemma}
	\begin{proof}
		Consider
		\[
		 R_0=\bigoplus_{j=2}^3
		 \bigl(\Hom(U_1,U_j)\oplus\Hom(U_j,U_1)\bigr),\qquad \dim R_0=16.
		\]
		The group $B$ acts on $R_0\subset\mathfrak{sl}(W)$ by conjugation.
		Let a generator of $\mu_4(\kbar)$ act on $R_0$ by
		$\beta(Z)=-\delta Z^t\delta^{-1}$.
		Since $\beta(gZg^{-1})=\theta(g)\beta(Z)\theta(g)^{-1}$,
		these actions define a representation of $K=B\rtimes\mu_4$.
		We set $$R=R_0\oplus k.$$ Let $K$ act $R$ by acting on $k$ through the
		projection $K\to\mu_4$ and the embedding $\mu_4\hookrightarrow\GL_1$.
		
		Take $x=(X_2,X_3,Y_2,Y_3,z)\in R(\kbar)$ in general position,
		where $X_j\in \Hom(U_1,U_j)$ and $Y_j\in \Hom(U_j,U_1)$.
		Since $z\ne0$, its stabilizer lies in $B$.
		Let $[g_1,g_2,g_3]\in B(\kbar)$ be an element stabilizing $x$.
		Invertibility of the $X_j$ gives
		\[
		 g_j=X_jg_1X_j^{-1},\qquad
		 g_1(Y_jX_j)=(Y_jX_j)g_1\qquad(j=2,3).
		\]
		The composites $Y_2X_2,Y_3X_3$ are general endomorphisms of $U_1$.
		By Lemma~\ref{lem:commutants}(i), their common commutant
		is scalar. Thus $g_i=\lambda I_{U_i}$ for every $i$, and the determinant
		condition gives $\lambda^6=1$. Since the commutant equations are
		linear, their solutions remain precisely the scalar matrices over
		every $\kbar$-algebra. Thus the stabilizer group scheme is
		$\mu_6/\mu_2\simeq\mu_3$, also in characteristic three.
		Hence $K/\mu_3$ acts generically freely on $R$,
		and Lemma~\ref{lem:prime-to-p-generic-upper} gives
		\[
		 \ed_k(K;2)\le\dim R-\dim K=17-11=6.\qedhere
		\]
	\end{proof}
	
	\subsection{Conclusion of the proof}
    We now have all the ingredients required to compute the essential $2$-dimension of $G$.
    
	\begin{proposition}\label{prop:halfspin12}
		 $\ed_k(G;2)=6$.
	\end{proposition}
	\begin{proof}
		Lemmas~\ref{lem:halfspin-stabilizer}--\ref{lem:halfspin-upper} give
		$\ed_k(G;2)\le\ed_k(K;2)\le6$.
		For the lower bound, consider the maximal abelian subgroup
		$F_3\simeq\mu_4\times\mu_2^5$ of $\HSpin_{12,\overline{k}}$ constructed in 
		\cite[\S3.5, (73), p.~233]{yu2016maximal-type-e}. Note that \cite{yu2016maximal-type-e} assumes $\overline{k} = \bC$, but the construction applies to all algebraically closed fields $\overline{k}$ such that $\Char(\overline{k})\neq 2$ by \cite[Theorem~5.4]{friedlander-mislin1988}.
		The centralizer $C_G(F_3)$ is finite. Otherwise, the reductive group $C_G(F_3)^{\circ}$ would contain a positive-dimensional
		torus $T$ and the subgroup $\langle F_3,T[8]\rangle \subset G$ would properly contain $F_3$, contradicting its maximality.
		Since $F_3$ has rank six, \cite[Theorem~1.2(b)]{gille-reichstein}
		and \eqref{eq:base} give
		\[
		 6\le\ed_{\kbar}(G_{\kbar};2)\le\ed_k(G;2).\qedhere
		\]
	\end{proof}

	\section{Groups of type \texorpdfstring{$E_7$}{E7} at two}\label{sec:binary}

	Throughout this section, assume $\Char(k)\ne2$ and let $G$ be a split
	group of type $E_7$.

	\subsection{The root model and the lower bounds}
	Let $a_1,\ldots,a_7$ be the seven nonzero vectors of $\F_2^3$.
	The binary simplex code is
	\[
	\mathcal C=\{(\lambda(a_1),\ldots,\lambda(a_7)):
	\lambda\in(\F_2^3)^*\}\subset\F_2^7.
	\]
	The code $\mathcal C$ has dimension three, and its dual
	$\mathcal C^\perp$ has dimension four.

	There exist pairwise orthogonal roots
	$\alpha_1,\ldots,\alpha_7\in Q(E_7)$, of squared length two, such that
	\begin{equation}\label{eq:e7-roots}
	\Phi(E_7)=\{\pm\alpha_i:1\le i\le7\}\ \cup\
	\left\{\frac12\sum_{i\in\operatorname{supp}(c)}\epsilon_i\alpha_i:
	0\ne c\in\mathcal C,\ \epsilon_i=\pm1\right\}.
	\end{equation}
	See Construction A in \cite[Chapter~5, Sections 2.1 and~2.5]{conway-sloane-sphere-packings}.
	The roots $\pm\alpha_i$ form the root subsystem $A_1^7\subset E_7$.
	Put $Q_0=\bigoplus_i\Z\alpha_i$ and identify
	$(\frac12Q_0)/Q_0$ with $\F_2^7$ by
	$\frac12\sum_i n_i\alpha_i+Q_0\mapsto(n_i\bmod2)_{i=1}^7$. Then
	\[
	Q(E_7)/Q_0=\mathcal C,\qquad
	P(E_7)/Q_0=\mathcal C^\perp.
	\]
	The first equality follows because the roots in \eqref{eq:e7-roots} generate
	$Q(E_7)$ and their images generate $\mathcal C$.
	The second equality uses the pairing between $P(E_7)$ and $Q(E_7)$.
	Integrality of the inner product $\langle w,\alpha_i\rangle$ where $w\in P(E_7)$ and $1\leq i\leq 7$ implies 
	$P(E_7)\subset \frac12Q_0$. Pairing with the remaining roots shows that an element $x\in \frac12Q_0$ lies in $P(E_7$) precisely
	when $\sum_i n_i c_i$ is even for every $c\in\mathcal C$.

	\begin{lemma}\label{lem:e7-lower}
	We have
	\begin{equation}\label{eq:e7lower}
	\ed_k(E_7^{\sc};2)\ge11,\qquad
	\ed_k(E_7^{\ad};2)\ge27.
	\end{equation}
	\end{lemma}
	\begin{proof}
	By \eqref{eq:base}, we may assume that $k$ is $2$-closed.
	Let $T\subset G$ be a split maximal torus and put $L=X^*(T)$.
	Here $L=P(E_7)$ if $G=E_7^{\sc}$ and $L=Q(E_7)$ if $G=E_7^{\ad}$.
	The identifications above give $L/Q_0=\mathcal C^\perp$ and
	$L/Q_0=\mathcal C$, respectively. Set $D=\bigcap_{i=1}^7\ker(\alpha_i:T\to\mathbb G_m)$ and $K=C_G(D)$. Since the roots $\alpha_i$ generate $Q_0$, restriction to $D$ identifies $X^*(D)$ with $L/Q_0$. Denote the quotient map by $\varepsilon: L \to X^*(D)=L/Q_0$.
	Let $\lambda=\tfrac12\sum_j n_j\alpha_j\in L$. Each generator $s_{\alpha_i}$ of $S=W(A_1^7)$ replaces $n_i$ by $-n_i$ and fixes the other coefficients. The weight of
	$\varepsilon(\lambda)$ is the number of odd coefficients $n_i$.
	If this weight is $w$, changing the signs of these coefficients
	gives at least $2^w$ distinct elements of $S\lambda$.

	Every nonzero word of $\mathcal C$ has weight four.
	A word $(c_i)\in\F_2^7$ lies in $\mathcal C^\perp$ exactly when
	$\sum_i c_i a_i=0$. Any $0\neq w\in \mathcal C^\perp$ has weight at least $3$ because the smallest nonempty sets of distinct nonzero vectors with sum zero are  triples $\{a,b,a+b\}$. Thus Corollary~\ref{cor:graded-orbits} gives
	\[
	R(K,D)\ge
	\begin{cases}
	4\cdot8=32,&G=E_7^{\sc},\\
	3\cdot16=48,&G=E_7^{\ad}.
	\end{cases}
	\]
	The roots trivial on $D$ are precisely $\pm\alpha_i$, so
	$\dim K=\dim T + |\Phi_D|=7+14=21$.

	Note that $D\subset T[2]$ and no root lies in $2L$.
	Indeed, every root $\beta$ pairs to $-1$ with some coroot,
	so $\beta/2$ pairs to $-1/2$ with that coroot. %This is clear for the simple roots because the diagram is connected and simply laced (take <\alpha_i,\alpha^{\vee}_i+1> where the two roots are connected. Every root is Weyl-conjugate to a simple root because the root system is reduced.
    Since elements of $L$ pair integrally with every coroot, $\beta/2\notin L$.
	The product $s_{\alpha_1}\cdots s_{\alpha_7}$ acts as $-1$ on $L$.
	It therefore fixes $T[2]$ pointwise and has no nonzero fixed vector
	in $L_{\mathbb Q}$.
	Lemma~\ref{lem:root-free-enlargement}, with $D'=T[2]$, shows that
	$K$ admits an anisotropic torsor over a $2$-closed extension of $k$.
	Applying the lower bound \eqref{eq:toral-bound} now gives
	\eqref{eq:e7lower}.
	\end{proof}

	\begin{lemma}\label{lem:e7sc-upper}
	We have $\ed_k(E_7^{\sc};2)\le11$.
	\end{lemma}
	\begin{proof}
	By Lemma~\ref{lem:two-specialization}, it suffices to work over $\Q$.
	Then \cite[Theorem~7.9]{lotscher2017slice} gives the stronger bound
	$\ed_{\Q}(E_7^{\sc})\le11$.
	\end{proof}

		\subsection{The adjoint upper bound}\label{sec:e7ad}
	\label{sec:e7-upper-subgroup}
	By Lemma~\ref{lem:two-specialization}, it suffices to prove the
	upper bound over $\Q$. We therefore take $k=\Q$ and put $G=E_7^{\ad}$.
	By \cite[Lemma~7.2]{lotscher2017slice}, $E_7^{\sc}$ contains
	$\widetilde H\rtimes S_3$, where $\widetilde H$ is a connected subgroup
	of type $D_4A_1^3$. Let $\pi:E_7^{\mathrm{sc}}\to G$ be the adjoint quotient and put $H=\pi(\widetilde H)$. The image of $\widetilde H\rtimes S_3$ under $\pi$ is $H\rtimes S_3$ because  $Z(E_7^{\sc})\subset\widetilde H$. Since $H$ has type
	$D_4A_1^3$, its simply connected cover is
	\[
	H^{\sc}=\Spin_8\times\SL(A)\times\SL(B)\times\SL(C),
	\]
	where $A,B,C$ are two-dimensional $k$-vector spaces.
	Write $V,S^+,S^-$ for the vector and two half-spin modules of
	$\Spin_8$, equipped with invariant nondegenerate symmetric forms;
	see \cite[Propositions~35.7--35.8]{boi}.
	The branching table in
	\cite[Chapter~12, Table~4, row~36]{thomas2021irreducible}
	pairs these three modules with the three pairwise tensor products
	of the natural $\SL_2$-modules. We label the factors so that $V$
	occurs with $A\otimes B$ and $S^+$ with $A\otimes C$. Then
	\begin{equation}\label{eq:133}
	\begin{split}
	\Lie(G)={}&\Lie(H)\oplus(V\otimes A\otimes B)\\
	&\oplus(S^+\otimes A\otimes C)\oplus(S^-\otimes B\otimes C).
	\end{split}
	\end{equation}
	Put $Z=Z(\Spin_8)$, and write $\alpha,\beta,\gamma=\alpha\beta$
	for its characters on $V,S^+,S^-$, respectively.

	\begin{lemma}\label{lem:e7-normalizers}
	The kernel of $H^{\sc}\to H$ is
	\begin{equation}\label{eq:e7ad-central-kernel}
	Z_{\ad}=\{(z,aI_A,\alpha(z)aI_B,\beta(z)aI_C):
	z\in Z,\ a\in\mu_2\}.
	\end{equation}
	There is a subgroup $\mathcal N\subset N_G(H)$ with
	$\mathcal N/H\simeq\Z/2\Z$ whose nonidentity component interchanges
	the first two tensor summands of \eqref{eq:133}. The inclusion
	$\mathcal N\to G$ is $2$-surjective.
	\end{lemma}
	\begin{proof}
	The kernel of $H^{\sc}\to H$ is central. A central element
	$(z,aI_A,bI_B,cI_C)$, with $z\in Z$ and $a,b,c\in\mu_2$,
	acts trivially on $\Lie(H)$ and acts on the three tensor summands
	in \eqref{eq:133} by the respective scalars
	\[
	\alpha(z)ab,\qquad\beta(z)ac,\qquad\gamma(z)bc.
	\]
	Since the adjoint representation of $G$ is faithful, this element
	lies in the kernel exactly when all three scalars equal one.
	As $\gamma=\alpha\beta$, these conditions are equivalent to
	$b=\alpha(z)a$ and $c=\beta(z)a$, giving \eqref{eq:e7ad-central-kernel}.

	The subgroup $S_3$ acts by all permutations of the three $A_1$
	factors; see \cite[\S~8.1.1]{thomas2021irreducible}.
	Choose $\sigma\in S_3$ exchanging $\SL(B)$ and $\SL(C)$ and
	fixing $\SL(A)$. The three tensor summands in \eqref{eq:133}
	are distinguished by which $\SL_2$ factor acts trivially.
	Thus $\sigma$ interchanges the first two summands and preserves
	the third.
	Hence $\mathcal N=H\rtimes\langle\sigma\rangle$ has the asserted
	action on the tensor summands. Its Weyl index is
	\[
	\frac{|W(E_7)|}{2|W(D_4)|\,|W(A_1)|^3}
	=\frac{2903040}{2\cdot192\cdot8}=945.
	\]
	Therefore Lemma~\ref{lem:weyl} gives $2$-surjectivity.
	\end{proof}

	\begin{lemma}\label{lem:e7ad-upper}
	We have $\ed_k(\mathcal N;2)\le27$.
	\end{lemma}
	\begin{proof}
	Consider the $\mathcal N$-representation
	\[
	W=(V\otimes A\otimes B)\oplus(S^+\otimes A\otimes C),
	\qquad \dim W=64.
	\]
	Let $(X,Y)\in W(\overline{k})$ be a point in general position.
	We start by showing that its stabilizer in $H^{\sc}$ is $Z_{\ad}$.
	Choose nonzero alternating forms on $A,B$ and give $E=A\otimes B$
	their product symmetric form. The tensor action gives an embedding
	$(\SL(A)\times\SL(B))/\Delta\mu_2\hookrightarrow\SO(E^*)$.
	We identify $X$ with the induced linear map $X:E^*\to V$.
	By Lemma~\ref{lem:quadratic-maps}(i), $X$ is injective and
	$U=\operatorname{im}X$ is nondegenerate. Put $Q=U^\perp$ and
	\[
	K=\operatorname{Stab}_{\Spin(U)\times\Spin(Q)\times\SL(A)\times\SL(B)}(X).
	\]
	By Lemma~\ref{lem:quadratic-maps}(i), the image of
	$\operatorname{Stab}_{H^{\sc}}(X)$ in $\SO(V)\times\SO(E^*)$
	lies in $\SO(U)\times\SO(Q)\times\SO(E^*)$.
	Lifting through $\Spin(U)\times\Spin(Q)\to\Spin(V)$, we obtain
	the surjection
	\[
	K\times\SL(C)\longrightarrow\operatorname{Stab}_{H^{\sc}}(X).
	\]
	Since the homomorphism $\SL(A)\times\SL(B)\to\SO(E^*)$ has
	kernel $\Delta\mu_2$, Lemma~\ref{lem:quadratic-maps}(i) implies that
	the projection $K\to\Spin(U)\times\SL(A)\times\SL(B)$ has finite image.

	Let $S_U^\pm,S_Q^\pm$ be the two-dimensional half-spin modules,
	with their invariant alternating forms. By the restriction formula
	for an orthogonal direct sum, with the half-spin labels chosen
	compatibly, the pullback of $S^+$ along
	$\Spin(U)\times\Spin(Q)\to\Spin_8$ is
	\[
	S^+=(S_U^+\otimes S_Q^+)\oplus(S_U^-\otimes S_Q^-);
	\]
	see \cite[\S~6.2]{dedieu2022automorphisms}.
	Choose a nonzero alternating form on $C$ and write $Y$ as two
	independent maps $Y_\pm:M_\pm^*\to N_\pm$, where
	\[
	M_\pm=S_U^\pm\otimes A,\qquad N_\pm=S_Q^\pm\otimes C.
	\]
	These spaces have the product symmetric forms. Let
	$F_\pm\subset\GL(M_\pm^*)$ be the images of $K$. These groups
	are finite because the actions factor through the finite image of
	$K\to\Spin(U)\times\SL(A)$.
	The maps $Y_\pm$ are general isomorphisms.
	Let $t=(u,q,A_0,B_0,C_0)\in K\times\SL(C)$ fix $Y$,
	where $A_0,B_0,C_0$ act on $A,B,C$, respectively.
	The operators $f_\pm\in F_\pm$ induced by $t$ on $M_\pm^*$
	preserve the pullback forms defined by $Y_\pm$.
	Lemma~\ref{lem:quadratic-maps}(ii)
	therefore gives $f_\pm\in\{I,-I\}$.
	For $i\in\{+,-\}$, write $f_i=\epsilon_i I$ and let $u_i,q_i$
	be the operators induced by $u,q$ on $S_U^i,S_Q^i$, respectively.
	Since $t$ acts on $M_i$ by $\epsilon_i I$ and fixes $Y_i$, we have
	\[
	u_i\otimes A_0=\epsilon_i I,\qquad
	q_i\otimes C_0=Y_i f_iY_i^{-1}=\epsilon_i I.
	\]
	Each tensor factor is therefore scalar. Write $A_0=aI_A$ and
	$C_0=cI_C$, with $a,c\in\mu_2$.
	The image $s\in\Spin_8$ of $(u,q)$ acts on each summand of $S^+$
	by $(\epsilon_i/a)(\epsilon_i/c)=(ac)^{-1}$.
	Since $\Spin_8\to\SO(S^+)$ is a central isogeny, $s\in Z(\Spin_8)$.
	Since $tX=X$ and $X$ is injective, $\alpha(s)aB_0=I_B$;
	the equality $tY=Y$ gives $\beta(s)ac=1$.
	Hence the image of $t$ belongs to $Z_{\ad}$ by
	\eqref{eq:e7ad-central-kernel}.
	We conclude that $H$ acts generically freely on $W$.

	Let $q_1$ be the quadratic form on $V\otimes A\otimes B$ induced
	by the product of the given forms on $V$ and $E=A\otimes B$. Transport $q_1$ by $\sigma$
	to get a form $q_2$ on $S^+\otimes A\otimes C$.
	Both forms are nondegenerate and $H$-invariant, and $\sigma$
	interchanges them. A point $(X,Y)$ fixed
	by the other component satisfies $q_1(X)=q_2(Y)$. A point in
	general position avoids this proper closed condition, so $\mathcal N$ acts
	generically freely. Lemma~\ref{lem:prime-to-p-generic-upper} gives
	\[
	\ed_k(\mathcal N;2)\le64-37=27.\qedhere
	\]
	\end{proof}

	\begin{proposition}\label{prop:e7two}
	For every field $k$ of characteristic different from two,
	\[
	\ed_k(E_7^{\sc};2)=11,\qquad \ed_k(E_7^{\ad};2)=27.
	\]
	If $\Char(k)\ne2,3$, then $\ed_k(E_7^{\sc})=11$.
	\end{proposition}
	\begin{proof}
	Lemma~\ref{lem:e7sc-upper} gives the simply connected upper bound.
	Lemmas~\ref{lem:e7-normalizers} and \ref{lem:e7ad-upper} give the
	adjoint upper bound over $\Q$, and Lemma~\ref{lem:two-specialization}
	extends it to every characteristic different from two.
	The reverse inequalities are Lemma~\ref{lem:e7-lower}.
	For $\Char(k)\ne2,3$, the ordinary upper bound $\ed_k(E_7^{\sc})\le11$ follows from \cite[Theorem~7.9]{lotscher2017slice}.
	\end{proof}

	\section{\texorpdfstring{$E_8$ and $\HSpin_{16}$}{E8 and HSpin16} at two}\label{sec:e8two}
	Throughout this section, we assume $\Char(k)\ne2$ and let $G=E_8$ be split.
	Let $Z=Z(\Spin_8)\simeq\mu_2^2$, and write $a,b,c$ for its three
	nonzero characters, with $c=a+b$. Let $V_a,V_b,V_c$ be the corresponding
	eight-dimensional vector and half-spin modules, each equipped with its
	invariant nondegenerate symmetric form. Put
	\[
	H=(\Spin_8\times\Spin_8)/\Delta Z,\qquad D=Z(H),\qquad W_i=V_i\otimes V_i.
	\]
	We identify $D$ with $Z$ by $[(z_1,z_2)]\mapsto z_1z_2$; then $D$ acts
	on $W_i$ by the character $i$.

	\subsection{The subgroups and their representations}
	We identify the root system $\Phi(E_8)\subset\mathbb R^8$ as in
	\cite[Plate~VII]{bourbaki2002lie}. By part~(VIII) of Plates~IV and~VII
	in \cite{bourbaki2002lie}, grouping the coordinates into two blocks of four
	gives the description
	\[
	L=Q(E_8)=\{(\lambda,\mu)\in P(D_4)^2:\lambda-\mu\in Q(D_4)\},
	\qquad Q_0=Q(D_4)^2.
	\]
	The roots in $L$ are precisely the vectors with squared norm two for the
	inner product $(x,y)=\sum_{i=1}^8x_iy_i$ on $\mathbb R^8$.
	Write $\Aut(L,\Phi(E_8))$ for the group of automorphisms of
	$L$ preserving the root system $\Phi(E_8)$.

	\begin{lemma}\label{lem:e8-normalizers}
	There is an embedding $H\subset G$ such that $C_G(D)^\circ=H$ and
	\begin{equation}\label{eq:E8-binary-sectors}
	\Lie(G)=\Lie(H)\oplus W_a\oplus W_b\oplus W_c.
	\end{equation}
	The quotient $N_G(H)/H\simeq S_3\times C_2$ has the following action:
	$S_3$ applies the same permutation of the central characters $a,b,c$
	to both $\Spin_8$ factors, and $C_2$ interchanges the two factors.
	Let $\mathcal N$ be the inverse image of
	$\langle(a\,b)\rangle\times C_2$. If $z_c$ is the nonidentity
	element of $\ker(c:D\to\mu_2)$, then
	\[
	\mathcal N\subset M:=C_G(z_c)\simeq\HSpin_{16}\subset G,
	\]
	and both inclusions are $2$-surjective.
	\end{lemma}
	\begin{proof}
	The roots in $Q_0$ form a subsystem of type $D_4^2$.
	Their root subgroups generate $H$ because $L$ consists exactly of the
	weights of $\Spin_8^2$ trivial on $\Delta Z$.
	The roots in $\Phi(E_8)$ that are trivial on $D$ are exactly those in $Q_0$.
	The three nontrivial cosets in $L/Q_0$ give the tensor summands in
	\eqref{eq:E8-binary-sectors}; see \cite[Lemma 3.7]{cohen1987finite},
	\cite[Examples~4.3 and~4.6]{garibaldi2016e8survey} and
	\cite[Chapter~12, Table~5, row~108]{thomas2021irreducible}.
	Since $\Char(k)\ne2$, these summands are separated by their distinct
	$D$-characters, so the displayed decomposition is a direct sum.

	We compute the stabilizer of $Q_0$ in $\Aut(L,\Phi(E_8))$.
	An element of this stabilizer permutes the two $D_4$ root systems.
	The automorphism group of each $D_4$ subsystem is $W(D_4)\rtimes S_3$, where
	$S_3$ permutes the three nonzero classes of $P(D_4)/Q(D_4)$;
	see \cite[Chapter~VI, Plate~IV(VIII), (XI)]{bourbaki2002lie}.
	The condition defining $L$ requires the two permutations to agree.
	Conversely, such pairs and factor interchange are isometries of $L$
	and hence preserve its roots. Thus, writing $\tau$ for factor interchange
	and $\Delta S_3$ for the diagonal subgroup of $S_3\times S_3$,
	\[
	\operatorname{Stab}_{\Aut(L,\Phi(E_8))}(Q_0)
	=(W(D_4)\times W(D_4))\rtimes(\Delta S_3\times\langle\tau\rangle).
	\]
	Since the Dynkin diagram of $E_8$ has no nontrivial automorphisms,
	we have $\Aut(L,\Phi(E_8))=W(E_8)$. Therefore the normalizer quotient is
	\[
	N_G(H)/H\simeq
	\operatorname{Stab}_{W(E_8)}(Q_0)/W(D_4)^2
	\simeq S_3\times C_2.
	\]
	Since $Z(H) = D$, $N_G(H)/H$ acts on $D$ by conjugation. Moreover, any element in $C_G(D)$ normalizes $C_G(D)^{\circ} = H$. Therefore the kernel of the $N_G(H)/H$-action on $D$ is $C_G(D)/H$. Factor interchange acts trivially on $D$, whereas $S_3$ acts
	faithfully on its nonzero characters. Hence $C_G(D)/H\simeq C_2$.
	Since the permutation $(a\,b)$ fixes $c$, the subgroup $\mathcal N$ fixes $z_c$.
	Conjugation by $N_G(H)$ permutes $a,b,c$, so we may take $V_c$ to be the vector representation.
	Its central character $c$ corresponds to $(1,0,0,0)+Q(D_4)$ in
	$P(D_4)/Q(D_4)$, the class of integral weights with odd coordinate sum.
	The roots trivial on $z_c$ are those in the integral classes $0,c$ of
	$L/Q_0$; they form a root system of type $D_8$.
	The centralizer is connected since $G$ is simply connected, and its character
	lattice $L=Q(D_8)+\Z\,\tfrac12(1,\ldots,1)$ is generated by the roots
	and a half-spin weight. Therefore $C_G(z_c)\simeq\HSpin_{16}$;
	see \cite[Example~4.3]{garibaldi2016e8survey}. Finally,
	\[
	\frac{|W(D_8)|}{4|W(D_4)|^2}=35,\qquad
	\frac{|W(E_8)|}{|W(D_8)|}=135.
	\]
	Both indices are odd, so Lemma~\ref{lem:weyl} proves $2$-surjectivity.
	\end{proof}

	\subsection{The lower bound}
	\begin{lemma}\label{lem:e8two-lower}
	We have $\ed_k(G;2)\ge72$.
	\end{lemma}
	\begin{proof}
	By \eqref{eq:base}, we may assume that $k$ is $2$-closed.
	Let $T\subset H$ be a split maximal torus and put $C=C_G(D)$.
	Since $D=Z(H)$ and $Q_0$ is the root lattice of $H$,
	$X^*(D)=X^*(T)/Q_0=L/Q_0$;
	see \cite[Proposition~21.8]{milne2017algebraic}.
	We denote the restriction to $D$ map by 
	\[
	\eps:L\twoheadrightarrow X^*(D) = L/Q_0\simeq\F_2^2.
	\]
	Recall that $W(D_4)=E_4\rtimes S_4$, where $E_4$ consists of the
	coordinate sign changes with an even number of minus signs.
	Let $\Pi=\langle(1234),(13)\rangle\subset S_4$, a Sylow
	$2$-subgroup, and put $P_4=E_4\rtimes\Pi$ and $S=P_4\times P_4$.
	Root reflections change weights by elements of $Q(D_4)$, so
	$W(D_4)$ acts trivially on $P(D_4)/Q(D_4)$.
	Hence $\eps\circ s=\eps$ for every $s\in S$, and $S$ fixes $D$ pointwise.

	We claim that $|P_4\lambda|\ge8$ for every
	$\lambda\in P(D_4)\setminus Q(D_4)$. Recall that
	\[
	P(D_4)=\Z^4\cup(\Z+\tfrac12)^4,\qquad
	Q(D_4)=\{\lambda\in\Z^4:\textstyle\sum_i\lambda_i\text{ is even}\}.
	\]
	If $\lambda$ is half-integral, all four coordinates are nonzero,
	so its eight $E_4$-translates are distinct.
	Otherwise, its \emph{parity support}
	$P(\lambda)=\{i:\lambda_i\text{ is odd}\}$ has size one or three.
	The cycle $(1234)\in\Pi$ gives four distinct translates of this support.
	Since $-I\in E_4$, each of these four supports occurs for at least
	two distinct orbit elements, $\mu$ and $-\mu$.
	Hence $|P_4\lambda|\ge4\cdot2=8$.

	For $(\lambda,\mu)\in L$, the two coordinates have the same class
	modulo $Q(D_4)$. If $\eps(\lambda,\mu)\ne0$, this class is nonzero, so
	\[
	|S(\lambda,\mu)|=|P_4\lambda|\,|P_4\mu|\ge8^2=64.
	\]
	Since $\dim_{\F_2}X^*(D)=2$, Corollary~\ref{cor:graded-orbits}
	gives $R(C,D)\ge2\cdot64=128$.

	Since $\Phi(E_8)$ is reduced, $\alpha/2\not\in L$ for all $\alpha \in \Phi(E_8)$; see \cite[Chapter VI, §1, no. 6, Corollary to Theorem 3]{bourbaki2002lie}. Thus $T[2]$ is root-free.
	The element $-1\in S$ fixes $T[2]$
	pointwise and has no nonzero fixed vector in $L_{\mathbb Q}$.
	Lemma~\ref{lem:root-free-enlargement}, with $D'=T[2]$, shows that $C$
	admits an anisotropic torsor over a $2$-closed extension. Since
	$\dim C=\dim H=56$, \eqref{eq:toral-bound} gives
	\[
	\ed_k(G;2)\ge128-56=72.\qedhere
	\]
	\end{proof}

	\subsection{The upper bound}
	\begin{lemma}\label{lem:e8two-upper}
	We have $\ed_k(\mathcal N;2)\le72$.
	\end{lemma}
	\begin{proof}
	The subspace $W=W_a\oplus W_b$ of $\Lie(G)$ is an $\mathcal N$-representation
	of dimension $128$. Let $\mathcal N_0\subset\mathcal N$ be the inverse
	image of the subgroup generated by factor interchange.
	We first determine the kernel of $\mathcal N_0\to\GL(W_b)$.
	An element $[(g_1,g_2)]\in H(\kbar)$ acts trivially on $W_b$ exactly when
	each $g_i$ acts on $V_b$ by a scalar $\lambda_i$, with $\lambda_2=\lambda_1^{-1}$.
	The inverse image of the scalar matrices under $\Spin_8\to\SO(V_b)$ is $Z$.
	Therefore the kernel of $H\to\GL(W_b)$ is
	\[
	Z_b=\{[(z_1,z_2)]:z_i\in Z,\ b(z_1)b(z_2)=1\},\qquad |Z_b|=2.
	\]
	An element of $\mathcal N_0\setminus H$ acts as
	$u\otimes v\mapsto Av\otimes Bu$, for some $A,B\in\GL(V_b)$.
	In particular, it acts non-trivially.
	Thus the kernel of $\mathcal N_0\to\GL(W_b)$ is $Z_b$.

	Use the symmetric form on $V_a$ to identify $W_a$ with $\End(V_a)$.
	Let $X$ be the generic point of $W_a$ and work over $\Omega=\overline{k(W_a)}$.
	Put $K_X=\operatorname{Stab}_{\mathcal N_{0,\Omega}}(X)$.
	Corollary~\ref{cor:equal-dimensional-stabilizers} and the fact that
	$\Spin_8^2\to\SO(V_a)^2$ has finite \'etale kernel show that
	$K_X\cap H$ is finite \'etale. Since $[\mathcal N_0:H]=2$,
	the group $K_X$ is finite \'etale.
	The nonidentity element of $Z_b$ acts as $-1$ on $W_a$, since $a,b$
	are independent. Hence $K_X\cap Z_b=1$.
	The action of $K_X$ on $W_{b,\Omega}$ is faithful because the kernel of
	the $\mathcal N_0$-action is $Z_b$ and $K_X\cap Z_b=1$.
	Therefore
	\[
	U_X=W_{b,\Omega}\setminus
	\bigcup_{1\ne f\in K_X(\Omega)}\ker(f-I)
	\]
	is nonempty and open.
	A generic second tensor $Y$ lies in $U_X$.
	All geometric points of the finite group $K_X$ are defined over $\Omega$.
	Any element $f$ of the geometric stabilizer of $(X,Y)$ in $\mathcal N_0$
	fixes $X$, hence lies in $K_X(\Omega)$.
	Since $fY=Y$ and $Y\in U_X$, we have $f=1$.
	We conclude that $\mathcal N_0$ acts generically freely on $W$.

	The tensor squares of the symmetric forms on $V_a,V_b$ give nondegenerate
	$H$-invariant quadratic forms $q_a,q_b$ on $W_a,W_b$, respectively.
	The two connected components of $\mathcal N\setminus\mathcal N_0$
	correspond to $(a\,b)$ and $(a\,b)\tau$ in $\mathcal N/H$, where
	$\tau$ interchanges the two factors. Choose representatives $n_1,n_2$ of
	these components. They interchange $W_a,W_b$.
	Since $n_i$ normalizes $H$, the form $Y\mapsto q_a(n_iY)$ is $H$-invariant;
	irreducibility of $W_b$ and Schur's lemma give
	$q_a(n_iY)=d_iq_b(Y)$ for some $d_i\ne0$.
	By $H$-invariance, $q_a(hn_iY)=q_a(n_iY)$ for $h\in H$.
	If $hn_i\in\mathcal N(\kbar)$ fixes $(X,Y)$, then $q_a(X)=d_iq_b(Y)$.
	Each equation defines a proper hypersurface of $W$.
	Excluding them proves that $\mathcal N$ acts generically freely on $W$.
	Lemma~\ref{lem:prime-to-p-generic-upper}
	now gives
	\[
	\ed_k(\mathcal N;2)\le\dim W-\dim\mathcal N=128-56=72.\qedhere
	\]
	\end{proof}

	\begin{proposition}\label{prop:e8two}
	For the split groups, $\ed_k(E_8;2)=\ed_k(\HSpin_{16};2)=72$.
	\end{proposition}
	\begin{proof}
	Lemmas~\ref{lem:e8-normalizers}--\ref{lem:e8two-upper} give
	\[
	72\le\ed_k(E_8;2)\le\ed_k(\HSpin_{16};2)
	\le\ed_k(\mathcal N;2)\le72.\qedhere
	\]
	\end{proof}

	\section{\texorpdfstring{$E_8$}{E8} at three}\label{sec:e8three}
	Throughout this section, we assume $\Char(k)\ne3$. 
	Put
	\begin{equation}\label{t3-eq:code}
		\Ctet=\langle u,v\rangle\subset\F_3^4,
		\qquad u=(1,1,1,0),\quad v=(0,1,-1,1).
	\end{equation}
	This error-correcting code is called the \emph{tetracode}. It is the unique
	self-dual code in $\F_3^4$ up to permuting coordinates and changing their
	signs (see \cite[(30) and Table~VIII]{rains2002self}).
	Every non-zero word in $\Ctet$ has weight three.
	
	\begin{proposition}\label{prop:e8three}
		Let $G=E_8$ be split over $k$. There exist inclusions
		\[
		H=\SL_3^4/(\F_3^4/\Ctet)^{\mathrm D}
		\ \subset\ K=(E_6^{\sc}\times\SL_3)/\mu_3\ \subset G,
		\]
		where $\mu_3$ is embedded into $Z(E_6^{\sc}\times\SL_3) = \mu_3 \times \mu_3$ via $z\mapsto (z,z^{-1})$. Every $K$-torsor reduces to $H$ after an extension of degree at most two.
		The inclusions $K\subset G$ and $H\subset G$ are $3$-surjective, and
		\[
		\ed_k(G;3)=\ed_k(K;3)=\ed_k(H;3)=\ed_k(H)=22.
		\]
	\end{proposition}
	
	\subsection{The groups and their representations}\label{t3-sec:models}
	Fix a split maximal torus $T$ of $G$. Deleting $\alpha_7$ from the
	extended $E_8$ diagram in Bourbaki's numbering gives the root subsystem
	$E_6+A_2$ \cite[Ch.~VI, Plate~VIII]{bourbaki2002lie}. The subgroup
	generated by $T$ and the corresponding root groups is $K$
	by \cite[Theorem~4.4, Table~4, p.~41]{duan-liu-centralizers}.
	The Weyl group index is
	\begin{equation}\label{t3-eq:weyl-index}
		[W(E_8):W(E_6)\times W(A_2)]=2240.
	\end{equation}
	Since this index is prime to three, Lemma~\ref{lem:weyl}(ii) shows that
	$K\subset G$ is $3$-surjective.

	Put $\mathcal A=M_3(k)$ and let $J_0=J(\mathcal A,1)$ be the
	split Albert algebra given by the first Tits construction
	\cite[p.~524 and Example~39.5(7)]{boi}. We identify $E_6^{\sc}$
	with the group of linear transformations of $J_0$ preserving its
	cubic norm $N$ as in \cite[Proposition~2.1]{alsaody2021albert}. We use the vector space
	decomposition $J_0=\mathcal A^+\oplus\mathcal A_1\oplus\mathcal A_2$
	of \cite[Remark~39.3]{boi} to describe a regular subgroup of
	type $A_2^3$ in $E_6^{\sc}$ (see also
	\cite[\S~3, Example~4]{manivel2006configurations}).
	Let $A,B,C,D_0$ be labelled copies of $k^3$ with their standard bases. Write
	\begin{equation}\label{t3-eq:J}
		J_0=\Hom(B,A)\oplus\Hom(C,B)\oplus\Hom(A,C).
	\end{equation}
	Taking matrices in these bases identifies the three summands with
	$\mathcal A^+,\mathcal A_1,\mathcal A_2$, respectively.
	By \cite[p.~523]{boi}, the norm in these coordinates is
	\begin{equation}\label{t3-eq:albert-norm}
		N(X,Y,Z)=\det X+\det Y+\det Z-\operatorname{tr}(XYZ).
	\end{equation}
	The action of $\SL(A)\times\SL(B)\times\SL(C)$ by composition
	preserves each determinant and conjugates $XYZ$ by the $\SL(A)$ factor,
	so it preserves $N$. Let $H_6$ be its image in $E_6^{\sc}$.
	The kernel of this action is the diagonal $\mu_3$.
	The factor $S=\SL(C)$ fixes the Jordan subalgebra $\mathcal A^+=\Hom(B,A)$ pointwise.
	The group $K$ acts faithfully on
	\begin{equation}\label{t3-eq:V}
		V=J_0\otimes D_0,\qquad \dim V=81;
	\end{equation}
	the central $\mu_3$ defining $K$ is the kernel of the action of
	$E_6^{\sc}\times\SL(D_0)$ on this tensor product.
	
	Let $H$ be the image of $H_6\times\SL(D_0)\to K$.
	On the three summands of $J_0\otimes D_0$, ordered as in \eqref{t3-eq:J},
	the center $\mu_3^4$ acts by $u+v$, $v$, and $v-u$, respectively.
	Since these characters span $\Ctet$, the kernel of $\SL_3^4\to H$
	is $(\F_3^4/\Ctet)^{\mathrm D}$ and $\dim H=32$.
	For the upper bound we will use the $H$-representation
	\begin{equation}\label{t3-eq:W}
		W=(A\otimes B^*\otimes D_0)\oplus(B\otimes C^*\otimes D_0),
		\qquad \dim W=54.
	\end{equation}
	Write $U=\Hom(B,A)\otimes D_0$ for the first summand of $W$.
	
	\subsection{The lower bound}\label{t3-sec:lower}
	\begin{lemma}\label{t3-lem:lower}
		We have $\ed_k(G;3)\ge22$.
	\end{lemma}
	\begin{proof}
	By \eqref{eq:base}, we may assume that $k$ is $3$-closed.
	Let $T\subset H$ be a split maximal torus. Put $D=Z(H)$, and write
	\[
	L=X^*(T)=Q(E_8),\qquad Q_0=Q(A_2)^4.
	\]
	The central quotient describing $H$ identifies $X^*(D)=L/Q_0$ with
	$\Ctet$. Thus restriction to $D$ is
	$\varepsilon:L\twoheadrightarrow X^*(D)=\Ctet$.
	Let $\sigma_i=(123)$ be in the $i$-th factor of $W(A_2)^4\simeq S_3^4$ and
	put $P=\langle\sigma_1,\ldots,\sigma_4\rangle\simeq C_3^4$.
	Each simple reflection changes a weight by a multiple of its root,
	so $P$ fixes $L/Q_0$ pointwise and lies in $W_D$.
	Let $\lambda\in L$ have nonzero image $\varepsilon(\lambda)\in\Ctet$.
	The codeword $\varepsilon(\lambda)$ has three nonzero coordinates.
	For each such $i$, the $i$-th component of $\lambda$ has orbit of size
	three under $\sigma_i$, since a $3$-cycle fixes no nonzero $A_2$-weight.
	Hence $|P\lambda|\ge27$, and Corollary~\ref{cor:graded-orbits} gives
	\[
	R(C_G(D),D)\ge2\cdot27=54.
	\]
	The roots in $Q_0$ form $A_2^4$, so $\dim C_G(D)=8+24=32$.
	
	Put $w=\sigma_1\sigma_2\sigma_3\sigma_4$ and $M=(1-w)L$.
	Since $w$ fixes $L/Q_0$ and $(1-w)(1-w^{-1})=3$, we have
	$3L\subset M\subset Q_0$.
	The subgroup $D'\subset T$ dual to $L\twoheadrightarrow L/M$
	therefore has $3$-power order and contains $D$.
	Normalize the Weyl group invariant inner product so that roots have squared
	length two. Since $1-w^{-1}$ is the adjoint of $1-w$, we have
	\[
	\|(1-w)\lambda\|^2=\langle (1-w) \lambda,(1-w)\lambda\rangle = \langle \lambda ,(1-w^{-1})(1-w)\lambda\rangle = 3\|\lambda\|^2\in6\Z.
	\]
	Thus $M$ contains no root. Moreover, $w$ acts trivially on $L/M$
	and has no nonzero fixed vector in $L_{\Q}$.
	Lemma~\ref{lem:root-free-enlargement} supplies an anisotropic
	$C_G(D)$-torsor over a $3$-closed extension, and
	\eqref{eq:toral-bound} gives
	\begin{equation}\label{t3-eq:G-lower}
		\ed_k(G;3)\ge54-32=22.\qedhere
	\end{equation}
	\end{proof}
	
	\subsection{The upper bound}\label{t3-sec:upper}
	\begin{lemma}\label{t3-lem:albert-stabilizer}
		Let $F$ be a separably closed extension of $k$ and let $V = J_0 \otimes_k D_0$ be the faithful $K$-representation \eqref{t3-eq:V}. For $x\in V(F)$ in general position, $\Stab_{E_6^{\sc}}(x)$ is conjugate to $S$ by an
		element of $E_6^{\sc}(F)$.
	\end{lemma}
	\begin{proof}
		Choose a basis of $D_0$ and write $x=(x_0,x_1,x_2)$ in $J_0^3$.
		The cubic norm of $x_0$ is nonzero, so we may rescale $x_0$ to
		norm one without changing the stabilizer of the triple. The norm-one elements form
		the orbit of $1_{J_0}$ under $E_6^{\sc}$, with smooth stabilizer
		$\Aut(J_0)$ \cite[Proposition~2.4]{alsaody2021albert}.
		As $F$ is separably closed, we may thus take $x_0=1_{J_0}$.

		By \cite[Proposition 39.20]{boi}, % \cite[Lemma~1, assertion~$(*)$ on p.~1134]{tits92}
		the other two entries generate a nine-dimensional central simple
		Jordan subalgebra. Over $F$ an automorphism of $J_0$ carries it to
		the first summand $\mathcal A_F^+=M_3(F)^+$ \cite[Theorem~39.14(1)]{boi}.\footnote{KMRT classify pairs consisting of an Albert algebra
		and an embedded nine-dimensional central simple Jordan subalgebra in terms of a Galois
		cohomology set, so over a separably closed field there is only one isomorphism class.}
		An automorphism fixes $x_1,x_2$ exactly when it fixes the
		subalgebra they generate pointwise. By \cite[Proposition~39.11]{boi},
		the pointwise stabilizer of $\mathcal A_F^+$ consists of the maps
		$(a,a_1,a_2)\mapsto(a,a_1u^{-1},ua_2)$ for $u\in\SL_1(\mathcal A_F)$. This is the action of $S=\SL(C)$ in \eqref{t3-eq:J}.
	\end{proof}

	\begin{lemma}\label{t3-lem:reduction}
		Every $K$-torsor admits reduction of structure to $H$ after an extension of degree at
		most two. In particular, $H\subset G$ is $3$-surjective.
	\end{lemma}
	\begin{proof}
		Let $\xi$ be a $K$-torsor over $F/k$. Since $K$ is connected, Lang's
		theorem implies that $\xi$ is trivial if $F$ is finite. We may thus assume that $F$
		is infinite. Let $F_s$ be a separable closure of $F$.

		Put $Z=Z(S)\simeq\mu_3$. A nonidentity point of $z\in Z(\overline{k})$ lies
		in $Z(H_6)$ and acts by three distinct scalars on the three summands
		of $J_0$ in \eqref{t3-eq:J}. It therefore lies outside $Z(E_6^{\sc})$.
		By \cite[Example~14.21, pp.~119--120]{malle2011linear}, we have $C_{E_6^{\sc}}(z)=H_6$. Since $\SL(D_0)$ centralizes $Z$, this implies
		$$C_K(Z)=H_6\cdot\SL(D_0)=H.$$
		
		Let $a_{\sigma}'\in K(F_s)$ be a $\Gal(F_s/F)$-cocycle representing $\xi$.
		Choose an $F$-point in general position $x'\in {}_{a'_{\sigma}}V(F)$.
		Over $F_s$ the $E_6^{\sc}$-stabilizer of $x'$ is $gSg^{-1}$
		for some $g\in E_6^{\sc}(F_s)$ by Lemma~\ref{t3-lem:albert-stabilizer}.
		Consider the cohomologous cocycle $a_{\sigma} = g^{-1} a'_{\sigma} \sigma(g)$. The  $E_6^{\sc}$-stabilizer of the point $x = g^{-1}x'\in V(F_s)$ is $S$. Since $S$ is defined over $k$, $\sigma(x)$ has stabilizer $\sigma(S)=S$. The cocycle satisfies $a_\sigma\sigma(x)=x$. As $E_6^{\sc}$ is normal in $K$,
		$a_\sigma$ conjugates the stabilizer of $\sigma(x)$ to that of $x$,
		so it normalizes $S$ and its center $Z$. Conjugation on $Z$ gives a
		homomorphism $\Gal(F_s/F)\to\Aut(\mu_3)\simeq C_2$. Over the fixed
		field of its kernel the cocycle takes values in $C_K(Z)=H$.
		This field has degree at most two over $F$. The $3$-surjectivity
		of $H\subset G$ follows from \eqref{t3-eq:weyl-index}.
	\end{proof}

	The following elementary lemma is the last ingredient required for the
	proof of Proposition~\ref{prop:e8three}.

	\begin{lemma}\label{lem:finite-planes}
		Assume $k$ is algebraically closed. Let $\Gamma$ be a finite \'etale
		$k$-group with a representation $\rho:\Gamma\to\GL(E)$ and let
		$M$ be a vector space with $0<\dim M<\dim E$.
		For the action $(f,h)\cdot Y=\rho(f)Yh^{-1}$ of
		$\Gamma\times\GL(M)$ on $\Hom(M,E)$, the stabilizer of a general
		$Y$ is the finite \'etale subgroup
		\[
		\{(f,tI_M):\rho(f)=tI_E\}.
		\]
	\end{lemma}
	\begin{proof}
		Put $m=\dim M$. An element $g\in\GL(E)$ preserving every $m$-plane is scalar.
		For each $f\in\Gamma(k)$ with $\rho(f)$ nonscalar, the fixed locus
		$X_f=\{P\in\Gr(m,E):\rho(f)P=P\}$ is a proper closed subset.
		Since $\Gr(m,E)$ is irreducible,
		the finite union $X=\bigcup_f X_f$ is proper and closed.

		The morphism $Y\mapsto\operatorname{im}Y$ from the open set of
		injective maps $M\to E$ to $\Gr(m,E)$ is surjective. Thus a
		general $Y$ is injective with $\operatorname{im}Y\notin X$.
		If $(f,h)$ fixes $Y$, then $\rho(f)$ preserves $\operatorname{im}Y$,
		so $\rho(f)=tI_E$. The equation $\rho(f)Y=Yh$ gives $h=tI_M$.
		Since $Y$ is injective, projection identifies its stabilizer with
		a closed subgroup scheme of $\Gamma$, so it is finite \'etale.
	\end{proof}

	\begin{proof}[Proof of Proposition~\ref{prop:e8three}]
		It remains to prove that the $H$-representation $W$ of \eqref{t3-eq:W} is generically free.
		First we show that the stabilizer of a general $X\in U$ in
		$\SL(A)\times\SL(B)\times\SL(D_0)$ is finite \'etale.
		The Lie algebra of this stabilizer is the kernel of the differential
		$d_X\colon\sll_3^3\to T_XU\simeq U$ of the orbit map $g\mapsto gX$
		at the identity. If this kernel is zero, the stabilizer is finite
		\'etale. The chosen bases identify $U$ with $M_3(k)^3$.
		For $X=(X_0,X_1,X_2)$ and $(L,R,M_0)\in\sll_3^3$, we have
		\begin{equation}\label{t3-eq:orbit-differential}
			\bigl(d_X(L,R,M_0)\bigr)_i
			=LX_i-X_iR+\sum_{j=0}^2(M_0)_{ij}X_j,
			\qquad i=0,1,2.
		\end{equation}
		Over $\kbar$, choose a primitive cube root $\zeta$ and take
		\[
		X_0=I_3,\qquad X_1=\diag(1,\zeta,\zeta^2),\qquad
		X_2=\begin{pmatrix}0&1&0\\0&0&1\\1&0&0\end{pmatrix}.
		\]
		Consider the cubic form $F_X(x)=\det(\sum_i x_iX_i)$. For these
		matrices, the $3\times3$ determinant formula
		\cite[\S4.2.1, p.~214]{margalit2019interactive} gives
		\[
			F_X(x)=(x_0+x_1)(x_0+\zeta x_1)(x_0+\zeta^2 x_1)+x_2^3
			=x_0^3+x_1^3+x_2^3.
		\]
		For $g=(a,b,d)$ we have $F_{gX}(x)=F_X(d^t x)$ since $\det a=\det b=1$.
		Differentiating this identity at $g=1$ in a direction $(L,R,M_0)\in\ker d_X$ gives
		$0=3\sum_{i,j}(M_0)_{ji}x_i^2x_j$. Comparing coefficients gives
		$M_0=0$ because $\Char(k)\ne3$. Taking $i=0$ in
		\eqref{t3-eq:orbit-differential} gives $L=R$ since $X_0=I_3$.
		Commuting with $X_1$ and $X_2$ forces $L$ to be scalar.
		Since $L$ has trace zero and $\Char(k)\ne3$, we get $L=R=0$.
		Thus $d_X$ is injective for this particular $X$. Therefore a
		$24\times24$ minor of $d_X$ is nonzero at this tensor.
		The entries of $d_X$ are linear in $X$, so this minor remains
		nonzero, and $d_X$ is injective on a dense open subset of $U$.

		From now on, we take $X = (X_0,X_1,X_2)$ to be the generic point of $U$ and work over
		$\Omega=\overline{k(U)}$. Let $K_X$ be the finite \'etale stabilizer
		of $X$ in $\SL(A)\times\SL(B)\times\SL(D_0)$. The stabilizer of
		$X$ in $\SL_3^4$ is $K_X\times\SL(C)$.
		Let $Y:C\to B\otimes D_0$ be the linear map corresponding to a general
		tensor in the summand $B\otimes C^*\otimes D_0$ of $W$. We show that
		$S_{X,Y}=\Stab_H(X,Y)$ is trivial.
		For the quotient map $\pi:\SL_3^4\to H$, the group
		$\pi^{-1}(S_{X,Y})$ is the stabilizer of $Y$ in $K_X\times\SL(C)$.
		By Lemma~\ref{lem:finite-planes}, $\pi^{-1}(S_{X,Y})$ is finite
		\'etale, and for each of its $\Omega$-points
		$(a,b,c,d)$ both $b\otimes d$ and $c$ are scalar. Thus
		$b=\beta I_B$ and $d=\delta I_{D_0}$ for some $\beta,\delta\in\Omega$.
		Since $X$ is generic,
		$X_0:B\to A$ is invertible. The first component of the equation $(a,b,d)\cdot X=X$ gives
		$\delta aX_0=\beta X_0$, so $a=(\beta/\delta)I_A$.
		It follows that $\pi^{-1}(S_{X,Y})$ consists of $4$-tuples of scalar
		matrices. Since $X$ and $Y$ are nonzero,
		$\pi^{-1}(S_{X,Y})=\ker(u+v)\cap\ker(v)=\ker\pi$, so $S_{X,Y}=1$.
		
		The generically free representation bound
		\cite[Proposition~3.13]{merkurjev-survey} gives
		$\ed_k(H)\le\dim W-\dim H=54-32=22$.
		Together with \eqref{t3-eq:G-lower},
		Lemma~\ref{t3-lem:reduction}, and the $3$-surjectivity of $K\subset G$,
		this yields
		\[
		22\le\ed_k(G;3)\le\ed_k(K;3)\le\ed_k(H;3)
		\le\ed_k(H)\le22.\qedhere
		\]
	\end{proof}
	\section{Adjoint \texorpdfstring{$E_6$}{E6} at three}\label{sec:e6}
	Let $G$ be a split adjoint group of type $E_6$ over a field $k$.

	\begin{proposition}\label{prop:e6ad}
		If $\Char(k)\ne3$, then $\ed_k(G;3)=12$.
	\end{proposition}

	We assume that $\Char(k)\ne3$ and that $k$ contains a primitive cube root
	of unity $\zeta$. We may adjoin $\zeta$ because $[k(\zeta):k]$ divides two
	and extensions of degree prime to three preserve essential $3$-dimension.
	We construct a six-dimensional subgroup $C\subset G$. Its component group
	gives the lower bound by its action on the root lattice. For the upper
	bound we show in characteristic zero that every $G$-torsor reduces to $C$
	after an extension of degree prime to three and that $C$ has a generically
	free representation of dimension $18$.

	\subsection{The subgroup \texorpdfstring{$C$}{C}}
	Let $H\subset G$ be the adjoint image of the subgroup $H_6\subset E_6^{\sc}$
	of Section~\ref{t3-sec:models}. Recall that $\SL_3^3$ acts on the three
	matrix summands of the split Albert algebra $J_0$ in \eqref{t3-eq:J} by
	\[
		(g_1,g_2,g_3)\cdot(M_1,M_2,M_3)
		=(g_1M_1g_2^{-1},\,g_2M_2g_3^{-1},\,g_3M_3g_1^{-1}).
	\]
	The group of scalar matrices preserving the of $J_0$ is $Z(E_6^{\sc})=\mu_3$. Therefore the kernel of $\SL^3_3\to H$ consists of all elements that act by a scalar on $J_0$. 
    A triple of matrices acts by a
	scalar on $J_0$ precisely when its factors are scalars $\lambda_i\in\mu_3$ and
	the ratios $\lambda_1/\lambda_2,\lambda_2/\lambda_3,\lambda_3/\lambda_1$
	are equal. For cube roots of unity this is equivalent to
	$\lambda_1\lambda_2\lambda_3=1$. Hence
	\[
		H=\SL_3^3/\Gamma,\qquad \Gamma=\{(\lambda_1,\lambda_2,\lambda_3)\in\mu_3^3:
		\lambda_1\lambda_2\lambda_3=1\}.
	\]
	The cycle $(M_1,M_2,M_3)\mapsto(M_2,M_3,M_1)$ on $J_0$ preserves the cubic
	norm \eqref{t3-eq:albert-norm} because the sum of the determinants and the
	trace of the product are cyclically invariant. Let $\tau\in G(k)$ be its
	image under $E_6^{\sc}\to G$. Conjugation by $\tau$ sends the class of
	$(g_1,g_2,g_3)$ in $H$ to the class of $(g_2,g_3,g_1)$.
	The natural action of $\SL_3^3$ on $V=(k^3)^{\otimes3}$ has kernel $\Gamma$,
	so $H$ acts faithfully on $V$. This action extends to the group $$K:=H\rtimes\langle\tau\rangle$$
	by setting $\tau(u_1\otimes u_2\otimes u_3)=u_2\otimes u_3\otimes u_1$.
	For the image $T$ of the three diagonal tori,
	$N_K(T)/T=W(A_2)^3\rtimes\langle\tau\rangle$ has index
	$51840/(6^3\cdot3)=80$ in $W(E_6)$. Lemma~\ref{lem:weyl} therefore
	gives $3$-surjectivity of $K\to G$.

	Let $(e_j)_{j\in\F_3}$ be the standard basis of $k^3$. We define operators by $Xe_j=e_{j+1}, Ze_j=\zeta^j e_j$ for all $j\in \F_3$. Set $$z=Z^{\otimes3}\in K(k) \qquad\text{and}\qquad C=C_K(z).$$
	The image in $K$ of $(g_1,g_2,g_3)\in\SL_3^3$ centralizes $z$ exactly when
	$(g_iZg_i^{-1}Z^{-1})_{i=1}^3\in\Gamma$, that is, when there exist
	$a_1,a_2,a_3\in\F_3$ such that
	\begin{equation}\label{e6-eq:centralizes-z}
		g_iZg_i^{-1}=\zeta^{-a_i}Z \qquad\text{and}\qquad \sum_{i=1,2,3} a_i=0.
	\end{equation}
	By $XZX^{-1}=\zeta^{-1}Z$, the conjugation identities in \eqref{e6-eq:centralizes-z}
	hold exactly when each $g_iX^{-a_i}$ commutes with $Z$. Since the
	eigenvalues of $Z$ are distinct, this is equivalent to each $g_iX^{-a_i}$
	being diagonal. Hence $C_H(z)=T\rtimes B$, where the subgroup $B\subset H$ is given by
	\[
		\{a=(a_1,a_2,a_3)\in\F_3^3:a_1+a_2+a_3=0\}\xrightarrow{\ \sim\ }B,\qquad
		a\longmapsto X^{a_1}\otimes X^{a_2}\otimes X^{a_3}.
	\]
	Since $\tau$ fixes $z$, we obtain
	\[
		C=T\rtimes P,\qquad P=B\rtimes\langle\tau\rangle,\qquad |P|=27.
	\]
	Under this isomorphism, $(1,1,1)$ maps to $\delta:=X^{\otimes3}\in B$.
	Cyclic permutation of the coordinates gives $B^\tau=(\tau-1)B=\langle\delta\rangle$.
	Thus $Z(P)=[P,P]=\langle\delta\rangle$.

	\subsection{The lower bound}\label{e6-sec:e6lower}
    Let $D\cong \mu_3^2$ be generated by $Z(H)$ and $z$.
	Restriction to $D$ gives the grading
	$\varepsilon\colon L=X^*(T)=Q(E_6)\twoheadrightarrow X^*(D)\simeq\F_3^2$
	of \cite[\S17]{ofek2026essential}\footnote{The proof of Proposition~17.1 in \cite{ofek2026essential} uses
		an order-nine subgroup of $W_{\varepsilon}$ generated by two elements denoted $\sigma_1\sigma_2\sigma_3$ and
		$\tau$. It turns out that the element $\sigma_1\sigma_2^{-1}$ also preserves the grading $\varepsilon$,
		and adjoining it gives the larger group $P$ of order~$27$ used here. In particular, the assertion that $\langle \sigma_1\sigma_2\sigma_3,\tau \rangle$ is a Sylow subgroup of $W_{\varepsilon}$ made in Remark~17.3 of \cite{ofek2026essential} is false. Using the larger subgroup $P\subset W_{\varepsilon}$ is what allows us to improve the lower bound on $\ed(E_6^{\ad};3)$.}.
    To see this, one checks that a character $\chi\in X^*(T)=Q(E_6)$ is trivial on $Z(H)$ if and only if it lies in the subsystem $Q(A_2^3)\subset Q(E_6)$. Write such a character as an integer combination
$\chi=\sum_{i,j}a_{ij}\beta_{ij}$  where $\beta_{i,1},\beta_{i,2}$ are simple roots for $A_2$ for all $1\leq i\leq 3$ as in \cite[Plate~I(II)]{bourbaki2002lie}. Since $\beta_{ij}(z)=\zeta^{-1}$ for every $i,j$,
$\chi$ is trivial on $z$ precisely when $\sum_{i,j}a_{ij}\equiv0\pmod3$.
Thus restriction to $D$ has the same kernel as the grading in
\cite[\S17]{ofek2026essential}. 

	Since $C=C_K(z)$ centralizes $D=\langle s,z\rangle$, the group $P=C/T$ preserves $\varepsilon$.
	Let $T_0\subset\SL_3$ be the diagonal torus. Pullback along the quotient
	$\pi:T_0^3\to T=T_0^3/\Gamma$ gives
	\[
		\pi^*:L\otimes\Q\xrightarrow{\sim}
		\bigl(X^*(T_0)\otimes\Q\bigr)^{\oplus3}
		=\bigl(\Q^3/\Q(1,1,1)\bigr)^{\oplus3}.
	\]
	On each summand $\delta=X^{\otimes3}$ cycles the coordinates, so
	$(1+\delta+\delta^2)\chi=0$ for all $\chi\in L$.
	A $\delta$-fixed $\lambda\in L$ therefore satisfies $3\lambda=0$, so $L^\delta=0$.
	If $0\ne\lambda\in L$ had an orbit of size one or three, $P$ would act on it
	through a $3$-subgroup of $S_3$, hence through a cyclic group. Then
	$[P,P]=\langle\delta\rangle$ would fix $\lambda$, a contradiction.
	Since $P$ is a $3$-group, we conclude that $|P\lambda|\ge9$ for all $\lambda\neq 0$.

	Since $D$ has rank two, Corollary~\ref{cor:graded-orbits} gives
	$R(C_G(D),D)\ge2\cdot9$. We have $\ker\varepsilon\cap \Phi(E_6) = \emptyset$ by the proof of \cite[Proposition 17.1]{ofek2026essential} and $L^{\delta} = 0$. Therefore applying \eqref{eq:grading-bound} gives
	\begin{equation}\label{e6-eq:e6lower}
		\ed_k(G;3)\ge R(C_G(D),D)-6\ge 18-6=12.
	\end{equation}

	\subsection{The upper bound}\label{e6-sec:e6upper}
	By Lemma~\ref{lem:two-specialization} applied to the split adjoint group
	of type $E_6$ over $\Z$, it suffices to prove the upper bound over $\Q$.
	We may adjoin $\zeta$, so for the rest of this subsection take $k=\Q(\zeta)$.

	\begin{lemma}\label{e6-lem:centralizer-reduction}
		The inclusion $C\to K$ is $3$-surjective.
	\end{lemma}
	\begin{proof}
		We use Nurmiev's classification of complex $3\times3\times3$ tensors to
		show that exactly eight $H$-conjugates of $z$ fix a general tensor.
		After twisting, one of the eight is defined over an extension of degree
		prime to three, giving the reduction to $C=C_K(z)$.

		In the basis $e_{ij\ell}=e_i\otimes e_j\otimes e_\ell$, put
		\begin{equation}\label{e6-eq:nurmiev-tensors}
			c_r=\sum_{i\in\F_3}e_{i,i+r,i-r},\qquad r\in\F_3.
		\end{equation}
		Let $S$ be the open subset of their span consisting of the tensors
		$x=\sum_r a_rc_r$ with
		\[
			a_0a_1a_2\ne0,\qquad (a_0^3+a_1^3+a_2^3)^3\ne(3a_0a_1a_2)^3.
		\]
		Let $O=H\cdot S\subset V$ be the union of the geometric $H$-orbits meeting $S$.
		After base change to $\mathbb C$, the locus $H_{\mathbb C}\cdot S_{\mathbb C}$
		is the union of the orbits in Nurmiev's first family. Nurmiev proves that this union
		is nonempty and open and that each $x\in S(\mathbb C)$ has stabilizer
		of order $81$ in $\SL_3^3$ \cite[\S2, p.~718, (1) and \emph{First family}]{nurmiev-cubic}.
		Since openness descends along $V_{\mathbb C}\to V$, $O$ is open over $k$.
		It is $H$-stable by construction. Since $\tau$ normalizes $H$ and fixes
		each $c_r$, it also preserves $O$. Thus $O$ is $K$-stable.

		For each $r\in \F_3$, the shift $\delta$ cycles the terms in \eqref{e6-eq:nurmiev-tensors}
		and $z$ fixes each term. Moreover, $z$ and $\delta$ commute because $ZX=\zeta XZ$. Thus
		$A=\langle z,\delta\rangle$ is an abelian group of order nine. For any geometric point
		$x=\sum_r a_rc_r$ of $S$, the field $k(a_0,a_1,a_2)$ embeds in $\mathbb C$.
		Since stabilizers commute with base change, Nurmiev's order calculation
		gives $|\Stab_H(x)|=81/|\Gamma|=9$. Hence $\Stab_H(x)=A$.
		Every nonidentity element of $A$ has the form $(X^aZ^b)^{\otimes3}$
		with $(a,b)\ne(0,0)$. For any $(a,b)\neq (0,0$), the nonscalar matrix $X^aZ^b\in\SL_3$ has order
		three and eigenvalues $1,\zeta,\zeta^2$. It follows that each
		element of $A\setminus\{1\}$ is geometrically $H$-conjugate to $z$.

		Let $a_{\sigma}'\in K(\bar F)$ be a $\Gal(\bar F/F)$-cocycle representing a $K$-torsor $\xi$ over $F/k$. Since $F$ is infinite, the open subset
		${}_{a_{\sigma}'}O$ of the $F$-vector space ${}_{a_{\sigma}'}V$ has an $F$-point $v$.
		As $H$ is normal in $K$, we may form the twisted group $A_v=\Stab_{{}_{a_{\sigma}'}H}(v)$ over $F$.
		Under the inclusion ${}_{a'_{\sigma}}V(F)\subset V(\bar{F})$, we have
		$v\in O(\bar F)=H(\bar F)S(\bar F)$, so $A_v$ is geometrically conjugate to $A$.
		The nonidentity
		elements of $A_v$ therefore form a finite \'etale $F$-scheme of degree eight.
		The degrees of its closed points sum to eight, so one has residue field
		$F'$ with $[F':F]$ prime to three.

		A nonidentity element $u\in A_v(F')$ is of the form $u=hzh^{-1}$ for some $h\in H(\bar F)$. Since $u$ is $F'$-rational, we have
		\begin{equation}\label{eq:e6_reduction_argument}
			 a_{\sigma}' \sigma(u) (a_{\sigma}')^{-1} = u \qquad \text{for all }\sigma\in \Gal(\bar{F}/F').
		\end{equation}
		Consider the cohomologous cocycle $a_\sigma = h^{-1}a'_{\sigma}\sigma(h)$ representing $\xi$. For any $\sigma \in \Gal(\bar{F}/F')$ we have
		$$a_{\sigma} \sigma(z) a_{\sigma}^{-1} = h^{-1}a'_{\sigma}\sigma(u)(a_{\sigma}')^{-1} h = h^{-1}uh = z$$
		by \eqref{eq:e6_reduction_argument}. Since $z\in H(k)$, this implies
		$a_\sigma\in C_K(z)=C$ for all $\sigma \in \Gal(\bar{F}/F')$. Thus $\xi_{F'}$ reduces to $C$.
	\end{proof}

	\begin{proof}[Proof of Proposition~\ref{prop:e6ad}]
		Write $V=\bigoplus_{r\in\F_3}V_r$, where $V_r=\ker(z-\zeta^r I_V)$.
		For all $r\in \F_3$, $V_r$ has a basis
		$$\cB_r = \{e_{ij\ell}:i+j+\ell=r\}.$$ Since $C$ centralizes $z$,
		$U=V_1\oplus V_2$ is a $C$-module of dimension $18$. We show that
		$C$ acts generically freely on $U$. Let $U^\times\simeq\mathbb G_m^{18}$
		be the open subset where all coordinates in the basis $\cB_1\cup \cB_2$ are nonzero.
		Let $t\in T(\overline{k})$ be the class of a tuple $(\operatorname{diag}(a_i),\operatorname{diag}(b_j),\operatorname{diag}(d_\ell))\in T_0^3$. The element $t$ fixes a point of
		$U^\times$ precisely when $a_i b_j d_\ell=1$ for all $i,j,l\in \F_3$ such that $i+j+\ell\ne0$.
		Taking $(i,j)=(0,0)$ and varying $l$ gives $d_1=d_2$. Similarly, taking $(i,j)=(0,1)$ gives
		$d_0=d_1$. By symmetry each matrix is scalar. Since $a_0b_0d_1=1$,
		the triple belongs to $\Gamma$. Thus $t = 1$ in $T(\overline{k})$. We conclude that $T$ acts freely
		by translations on $U^\times$.

		Let $\pi:U^\times\to Q=U^\times/T$ be the quotient map. If $c\in C$ fixes $u$,
		its image in $P$ fixes $\pi(u)$. When $\pi(u)$ has trivial $P$-stabilizer,
		$c$ lies in $T$, so $c=1$ by freeness of the $T$-action.
		Thus it suffices to show that $P$ acts generically freely on $Q$.
		Pullback along $\pi$ embeds $X^*(Q)$, of rank $12$, in $X^*(U^\times)$.
		Let $I=\{(i,j,\ell)\in\F_3^3:i+j+\ell\ne0\}$. The coordinate characters
		$\chi_{ij\ell}$ corresponding to the basis tensors $e_{ij\ell}$ for
		$(i,j,\ell)\in I$ form a $\mathbb Z$-basis of $X^*(U^\times)$.
		Since $\delta$ shifts all three indices by one, an element
		$\sum_{(i,j,\ell)\in I}m_{ij\ell}\chi_{ij\ell}\in X^*(U^\times)$ is fixed by $\delta$ 
		precisely when $m_{i+1,j+1,\ell+1}=m_{ij\ell}$ for all $(i,j,\ell)\in I$.
		The six entries $m_{0j\ell}$ with
		$j+\ell\ne0$ are then free and determine all the others. Hence
		$\operatorname{rank} X^*(U^\times)^\delta=6<12$, so $\delta$ acts
		nontrivially on $Q$. Every nontrivial normal subgroup of
		$P$ meets $Z(P)=\langle\delta\rangle$, so $P$ acts faithfully on $Q$.
		Since $P$ is finite, it acts generically freely on $Q$. Hence $C$ acts
		generically freely on $U$.
		Since $C\to K$ and $K\to G$ are $3$-surjective, we conclude that
		\[
			\ed_k(G;3)\le\ed_k(C;3)\le\dim U-\dim C=18-6=12,
		\]
		where the last inequality is the generically free representation
		bound \cite[Proposition~3.13]{merkurjev-survey}.
		Lemma~\ref{lem:two-specialization} extends this upper bound to every
		field of characteristic different from three. Together with
		\eqref{e6-eq:e6lower}, this proves the proposition.
	\end{proof}

%%%%%%%%%%%%%%%%%%%%%%%%%%%%%%%%%%%%%%%%%%%%%%%%%%%%%%%%%%%%%%%%

\bibliographystyle{amsalpha}
\bibliography{references}

\end{document}